\documentclass[twoside,12pt]{amsart}
\usepackage{mathrsfs}
\usepackage{amsfonts}
\usepackage[utf8]{inputenc}
\usepackage{amsmath}
\usepackage{float}
\usepackage{graphicx}
\usepackage{booktabs}
\usepackage{subfig}
\usepackage{bbold}
\usepackage{color}
\usepackage[shortlabels]{enumitem}
\usepackage[colorlinks=true,linkcolor=blue]{hyperref}
\usepackage[square,sort,comma,numbers]{natbib}

\usepackage{cleveref}

\numberwithin{equation}{section}
\newtheorem{theorem}{Theorem}[section]
\newtheorem{lemma}[theorem]{Lemma}
\newtheorem{corollary}[theorem]{Corollary}
\newtheorem{proposition}[theorem]{Proposition}

\newtheorem{remark}[theorem]{Remark}
\newtheorem{example}[theorem]{Example}
\newcommand{\R}{\mathbb{R}}

\newcommand{\msf}{\mathscr{F}_{k}}

\newcommand{\norm}[1]{\left\|#1\right\|}
\newcommand{\abs}[1]{\left| #1 \right|}
\newcommand{\lrp}[1]{\left(#1\right)}

\newcommand{\lrc}[1]{\left[ #1 \right]}

\def\d{\,{\mathrm{d}}}

\everymath{\displaystyle}

\title[Dunkl--Hausdorff and applications]{Dunkl--Hausdorff operators: sharp norms, Dunkl--Wigner transform and Parseval--Goldstein relations}

\date{}

\begin{document}
\author[H. Lamouchi]{Haithem Lamouchi}
\address{Faculty of Sciences of Tunis, University of Tunis El Manar, Tunis 2092, Tunisia}
\email{haithem.lamouchi@fst.utm.tn}

\author[F. Soltani]{Fethi Soltani}
\address{Facult\'e des Sciences de Tunis, Laboratoire d'Analyse Math\'ematique et Applications (LR11ES11), Universit\'e de Tunis El Manar, Tunis 2092, Tunisia}
\address{Ecole Nationale d'Ing\'{e}nieurs de Carthage, Universit\'{e} de Carthage, Tunis 2035,
Tunisia}
\email{fethi.soltani@fst.utm.tn}

\begin{abstract}
The Hausdorff operator $H_{\phi}$ and its adjoint $H^{\ast}_{\phi}$ associated with the multidimensional Dunkl transform are studied on the weighted Lebesgue spaces $L^p(\mathbb{R}^d,\mu_k)$, $1\leq p<\infty$. Boundedness results which are sharp for nonnegative kernels and intertwining relations with the Dunkl transform are proved, and the norms of the Dunkl--Hardy type operators with kernels $t^{-a}\mathbb{1}_{(1,\infty)}(t)$ are computed. Next, the Dunkl--Wigner transform of $H_{\phi}f$ and of $H^{\ast}_{\phi}f$ is expressed as a Hausdorff mean of Dunkl--Wigner transforms of $f$ with dilated windows, the norm of the Dunkl--Wigner transform in $L^2$ is computed, and it is shown that in rank one this transform satisfies no Moyal identity. Finally, Parseval--Goldstein type relations for $H_{\phi}$ and $H^{\ast}_{\phi}$ are obtained, together with their versions involving the Dunkl operators and the Dunkl Laplacian.
\end{abstract}
\maketitle

\section{Introduction}

Let $\phi$ be a measurable function on $\mathbb{R}_+:=(0,\infty)$. On the real line, the Hausdorff operator associated with $\phi$ is defined by
$$f\longmapsto\int_{\mathbb{R}_+}f\lrp{{x/t}}\frac{\phi(t)}{t}\d t,\quad x\in\mathbb{R}.$$
For suitable choices of $\phi$, this class of operators contains the Hardy operator and its adjoint, the Ces\`aro operators, the Hardy--Littlewood--P\'olya operator and the Riemann--Liouville fractional integral. Hausdorff operators on the real line were introduced by Georgakis \cite{Ge92}, and Liflyand and M\'oricz \cite{Li00} studied them on the real Hardy space $H^1(\mathbb{R})$. In several dimensions, they were studied by Brown and M\'oricz \cite{Br02} on $L^p(\mathbb{R}^n)$, by Andersen \cite{An03} on $L^p(\mathbb{R}^n)$, $H^1(\mathbb{R}^n)$ and $BMO(\mathbb{R}^n)$, and by Lerner and Liflyand \cite{Le07}, Weisz \cite{We04} and Chen and Zhu \cite{Ch14} on Hardy spaces, while Mirotin \cite{Mi20} showed that a normal Hausdorff operator on $L^2(\mathbb{R}^n)$ is unitarily equivalent to the multiplication by a matrix-valued function, its symbol. A general definition of Hausdorff operators on Euclidean spaces was proposed by Karapetyants and Liflyand \cite{KL20}. We refer the reader to the survey articles \cite{Li13,LM24} for the main results on Hausdorff operators and for further references.

The Dunkl transform $\mathscr{F}_k$ is associated with a finite reflection group $G$ on $\mathbb{R}^d$ and a nonnegative multiplicity function $k$. It was introduced by Dunkl \cite{Du92} and studied by de Jeu \cite{de93}, it reduces to the Fourier transform when $k=0$, and it is an isometry of $L^2(\mathbb{R}^d,\mu_k)$, where $\d\mu_k=c_kw_k\d y$ and $w_k$ is a $G$-invariant weight function, homogeneous of degree $2\gamma\geq0$ (see \Cref{sec:Dunkl_Harmonics}). The Dunkl transform has been the subject of many works in harmonic analysis, see for instance \cite{Ro03,Th05}. Since the measure $\mu_k$ is homogeneous of degree $2\gamma+d$, the Hausdorff operator adapted to the spaces $L^p(\mathbb{R}^d,\mu_k)$ is
$$H_{\phi}f(x):=\int_{\mathbb{R}_+}f\lrp{x/t}\frac{\phi(t)}{t^{2\gamma+d}}\d t,\quad x\in\mathbb{R}^d,$$
and its adjoint with respect to the inner product of $L^2(\mathbb{R}^d,\mu_k)$ is
$$H^{\ast}_{\phi}f(x)=\int_{\mathbb{R}_+}f(tx)\overline{\phi(t)}\d t,\quad x\in\mathbb{R}^d.$$
In rank one, that is, for $d=1$ and $G=\{\pm1\}$, the Dunkl--Hausdorff operator was studied by Daher and Saadi on the Hardy space $H^1_{\alpha}(\mathbb{R})$ \cite{Da19} and in connection with the continuous Dunkl wavelet transform \cite{Da20}, and by Jain, Fiorenza and Jain \cite{Ja21}, who characterized its boundedness on weighted Lebesgue spaces and computed its norm for a class of weights. In the multidimensional case, Daher and Saadi \cite{DS20} gave sufficient conditions for the boundedness of a Dunkl--Hausdorff operator on $L^p(\mathbb{R}^d,\mu_k)$ and on the Hardy space associated with the Dunkl operators, and determined its adjoint, and Jain, Singh, Madan and Jain \cite{Ja24} considered radially decreasing functions and monotone weights. Hausdorff operators were also studied for the Opdam--Cherednik transform by Mondal and Poria \cite{Mo22} and, together with the wavelet transform, for the multidimensional Fourier--Bessel transform by Soltani and Homrane \cite{SoHo25}.

Our purpose in this work is to study $H_{\phi}$ and $H^{\ast}_{\phi}$ on $L^p(\mathbb{R}^d,\mu_k)$ from the point of view of the Dunkl transform and of the Dunkl--Wigner transform built on it, and to derive the corresponding Parseval--Goldstein relations. The operator $H_{\phi}$ involves only the dilations $f_t:=t^{-(2\gamma+d)}f(\cdot/t)$ and the homogeneity of $\mu_k$, and the Dunkl structure enters through the relation $\mathscr{F}_k(f_t)=\mathscr{F}_k(f)(t\,\cdot)$. This relation gives
\begin{equation}\label{eq:intro_intertwining}
\mathscr{F}_k\circ H_{\phi}=H^{\ast}_{\overline{\phi}}\circ\mathscr{F}_k,\qquad\mathscr{F}_k\circ H^{\ast}_{\phi}=H_{\overline{\phi}}\circ\mathscr{F}_k,
\end{equation}
that is, on the frequency side $H_{\phi}$ acts as the adjoint operator associated with $\overline{\phi}$, and conversely. Relations \eqref{eq:intro_intertwining} are the main tool of this paper.

More precisely, in \Cref{sec:Dunkl_Hausdorff_Op} we prove that $H_{\phi}$ and $H^{\ast}_{\phi}$ are bounded on $L^p(\mathbb{R}^d,\mu_k)$, $1\leq p<\infty$, with norms at most
$$C_{\phi,p}:=\int_{\mathbb{R}_+}\frac{|\phi(t)|}{t^{(2\gamma+d)(1-{1/p})}}\d t\quad\mbox{and}\quad C^{\ast}_{\phi,p}:=\int_{\mathbb{R}_+}\frac{|\phi(t)|}{t^{{\lrp{2\gamma+d}/p}}}\d t$$
respectively, whenever these constants are finite (compare with \cite{DS20}), that these constants are the norms of $H_{\phi}$ and $H^{\ast}_{\phi}$ when $\phi$ is nonnegative, which is the multidimensional counterpart of rank-one results of \cite{Ja21}, and we establish \eqref{eq:intro_intertwining} on $L^1(\mathbb{R}^d,\mu_k)$. In \Cref{ex:Hardy_a}, we compute these constants for the Dunkl--Hardy type operators $\mathcal{H}_{k,a}$, associated with the kernels $t^{-a}\mathbb{1}_{(1,\infty)}(t)$, $a\in\mathbb{R}$, which reduce to the Dunkl--Hardy operator for $a=1$. These estimates are sharp. Next, in \Cref{sec:Dunkl_Wigner}, we compute the Dunkl--Wigner transform $\mathscr{V}_k $ introduced by Soltani \cite{So15} for the functions $H_{\phi}f$ and $H^{\ast}_{\phi}f$. For instance, if $C_{\phi,2}<\infty$ and $f,g\in L^2(\mathbb{R}^d,\mu_k)$, we prove that
$$\mathscr{V}_k (H_{\phi}f,g)(x,y)=\int_{\mathbb{R}_+}\mathscr{V}_k (f,g\lrp{s\cdot})\lrp{\lrp{x/s},sy}\phi(s)\d s,\quad(x,y)\in\mathbb{R}^d\times\mathbb{R}^d.$$
At $y=0$, this relation gives the Dunkl wavelet transform of $H_{\phi}f$ in terms of the Dunkl wavelet transform of $f$, for every window $g\in L^2(\mathbb{R}^d,\mu_k)$, which extends to several dimensions a relation obtained on the real line in \cite{Da20}. We also give the norm of $\mathscr{V}_k (f,g)$ in $L^2(\mu_k\otimes\mu_k)$, and we show that, in rank one with $k>0$, the transform $\mathscr{V}_k $ satisfies no Moyal identity. In \Cref{sec:Goldstein}, we derive Parseval--Goldstein relations, in the sense of Soltani and Ammari \cite{SoAm25}, for $H_{\phi}$ and $H^{\ast}_{\phi}$ on $L^1$ and on $L^2$, together with their versions involving the Dunkl operators and the Dunkl Laplacian. Some concluding remarks are given in \Cref{sec:Conclusion}. In a companion paper \cite{LS-B}, we use the Mellin symbol of $H_{\phi}$ to study the Dunkl wavelet transform of $H_{\phi}f$, the invertibility of the operators $I+H_{\psi}$, the spectrum of $H_{\phi}$ and the action of these operators on frames of $L^2(\mathbb{R}^d,\mu_k)$.

\section{The Dunkl harmonic analysis}\label{sec:Dunkl_Harmonics}

In this section we collect the facts of Dunkl harmonic analysis which are used in this paper, and we refer to \cite{de93,Du91,Du92,Ro03} for more details. The space $\mathbb{R}^d$ is equipped with the Euclidean inner product $\langle\cdot,\cdot\rangle$ and the norm $|y|:=\sqrt{\langle y,y\rangle}$. For $\alpha\in\mathbb{R}^d\backslash\{0\}$, we denote by
$$\sigma_\alpha y:=y-\frac{2\langle\alpha,y\rangle}{|\alpha|^2}\,\alpha,\quad y\in\mathbb{R}^d,$$
the orthogonal reflection with respect to the hyperplane $H_\alpha$ orthogonal to $\alpha$. Let $\Re$ be a root system in $\mathbb{R}^d$, that is, a finite subset of $\mathbb{R}^d\backslash\{0\}$ such that $\Re\cap\mathbb{R}\alpha=\{-\alpha,\alpha\}$ and $\sigma_\alpha(\Re)=\Re$ for every $\alpha\in\Re$, normalized by $|\alpha|^2=2$. The reflections $\sigma_\alpha$, $\alpha\in\Re$, generate a finite subgroup $G$ of the orthogonal group $O(d)$, called the reflection group of $\Re$. We fix $\beta\in\mathbb{R}^d\backslash\cup_{\alpha\in\Re}H_\alpha$ and the positive subsystem $\Re_+:=\{\alpha\in\Re:\langle\alpha,\beta\rangle>0\}$, so that $\Re$ is the disjoint union of $\Re_+$ and $-\Re_+$.

A multiplicity function on $\Re$ is a $G$-invariant function $k:\Re\rightarrow\mathbb{C}$. Throughout this paper, we assume that $k(\alpha)\geq0$ for all $\alpha\in\Re$, and we put $\gamma:=\sum_{\alpha\in\Re_+}k(\alpha)$. The weight function
$$w_k(y):=\prod_{\alpha\in\Re_+}|\langle\alpha,y\rangle|^{2k(\alpha)},\quad y\in\mathbb{R}^d,$$
is $G$-invariant and homogeneous of degree $2\gamma$. We denote by $\mu_k$ the measure on $\mathbb{R}^d$ given by $\d\mu_k(y):=c_kw_k(y)\d \mu_0(y)$, where $\mu_0$ is the Lebesgue measure and $c_k$ is the Mehta-type constant
$$c_k:=\left[\int_{\mathbb{R}^d}e^{-|y|^2/2}w_k(y)\d y\right]^{-1},$$
and by $L^p(\mathbb{R}^d,\mu_k)$, $1\leq p\leq\infty$, the corresponding Lebesgue spaces, with the norms
$$\norm{f}_{L^p(\mathbb{R}^d,\mu_k)}:=\left[\int_{\mathbb{R}^d}|f(y)|^p\d\mu_k(y)\right]^{1/p},\quad 1\leq p<\infty,\qquad \norm{f}_{L^{\infty}(\mathbb{R}^d,\mu_k)}:=\mathop{\rm ess\,sup}_{y\in\mathbb{R}^d}|f(y)|.$$
The space $L^2(\mathbb{R}^d,\mu_k)$, with the inner product $\langle f,g\rangle_{L^2(\mathbb{R}^d,\mu_k)}:=\int_{\mathbb{R}^d}f\,\overline{g}\d\mu_k$, is a Hilbert space. Since $w_k(-y)=w_k(y)$ and $w_k(ty)=t^{2\gamma}w_k(y)$ for $t>0$, the measure $\mu_k$ is invariant under $y\mapsto-y$, and
\begin{equation}\label{eq:homogeneity_mu_k}
\int_{\mathbb{R}^d}f\lrp{{y/t}}\d\mu_k(y)=t^{2\gamma+d}\int_{\mathbb{R}^d}f(y)\d\mu_k(y),\quad t>0,
\end{equation}
for every nonnegative measurable function $f$ on $\mathbb{R}^d$.

The Dunkl operators $\mathscr{D}_j$, $j=1,\ldots,d$, associated with $G$ and $k$ are the difference-differential operators defined, for a function $f$ of class $C^1$ on $\mathbb{R}^d$, by
$$\mathscr{D}_jf(y):=\frac{\partial f}{\partial y_j}(y)+\sum_{\alpha\in\Re_+}k(\alpha)\alpha_j\,\frac{f(y)-f(\sigma_\alpha y)}{\langle\alpha,y\rangle}.$$
For $x\in\mathbb{R}^d$, the system
$$\mathscr{D}_ju(x,\cdot)(y)=x_ju(x,y),\quad j=1,\ldots,d,\qquad u(x,0)=1,$$
has a unique analytic solution $y\mapsto E_k(x,y)$ on $\mathbb{R}^d$, called the Dunkl kernel \cite{Du91,de93}. The function $E_k$ extends to a holomorphic function on $\mathbb{C}^d\times\mathbb{C}^d$, and for $z,w\in\mathbb{C}^d$ and $\lambda\in\mathbb{C}$ we have (See \cite[Proposition 2.5]{Ro03})
\begin{equation}\label{eq:kernel_symmetry}
E_k(z,w)=E_k(w,z),\qquad E_k(\lambda z,w)=E_k(z,\lambda w).
\end{equation}
Moreover, by \cite{Ro99}, for every $x\in\mathbb{R}^d$ there exists a probability measure $\eta_x$ on $\mathbb{R}^d$, with support contained in the closed ball $\overline{B}(0,|x|)$ of center $0$ and radius $|x|$, such that
$$E_k(x,w)=\int_{\mathbb{R}^d}e^{\langle w,z\rangle}\d\eta_x(z),\quad w\in\mathbb{C}^d,$$
where $\langle w,z\rangle:=\sum_{j=1}^dw_jz_j$. Since $E_k(\pm ix,y)=E_k(x,\pm iy)$ by \eqref{eq:kernel_symmetry}, we deduce that
\begin{equation}\label{eq:ineq_Dunkl_kernel}
|E_k(\pm ix,y)|\leq1,\quad x,y\in\mathbb{R}^d.
\end{equation}

Taking $\lambda=0$ in \eqref{eq:kernel_symmetry}, we get $E_k(0,w)=E_k(x,0)=1$ for all $x\in\mathbb{R}^d$ and $w\in\mathbb{C}^d$.

The Dunkl transform was introduced by Dunkl in \cite{Du92} and studied further by de Jeu in \cite{de93}. For $f\in L^1(\mathbb{R}^d,\mu_k)$, it is defined by
\begin{equation}\label{eq:def_Dunkl_transform}
\mathscr{F}_k(f)(x):=\int_{\mathbb{R}^d}E_k(-ix,y)f(y)\d\mu_k(y),\quad x\in\mathbb{R}^d.
\end{equation}
For $k=0$, we have $E_0(-ix,y)=e^{-i\langle x,y\rangle}$ and $\d\mu_0(y)=(2\pi)^{-d/2}\d y$, so that $\mathscr{F}_0$ is the Fourier transform
$$\mathscr{F}(f)(x):=(2\pi)^{-d/2}\int_{\mathbb{R}^d}e^{-i\langle x,y\rangle}f(y)\d y,\quad x\in\mathbb{R}^d.$$
For all $f\in L^1(\mathbb{R}^d,\mu_k)$, the function $\mathscr{F}_k(f)$ is continuous on $\mathbb{R}^d$, by \eqref{eq:ineq_Dunkl_kernel} and Lebesgue's dominated convergence theorem, and
\begin{equation}\label{eq:F_k_L1_bound}
\norm{\mathscr{F}_k(f)}_{L^{\infty}(\mathbb{R}^d,\mu_k)}\leq\norm{f}_{L^1(\mathbb{R}^d,\mu_k)}.
\end{equation}

We shall use the following properties of $\mathscr{F}_k$.

\begin{theorem}[\cite{Du92,de93}]\label{theo:Dunkl_transform}
\begin{enumerate}[label=(\roman*)]
 \item Plancherel formula. The Dunkl transform $\mathscr{F}_k$ extends uniquely to an isometric isomorphism of $L^2(\mathbb{R}^d,\mu_k)$ onto itself. In particular,
   \begin{equation}\label{eq:F_k_Plancherel}
    \norm{f}_{L^2(\mathbb{R}^d,\mu_k)}=\norm{\mathscr{F}_k(f)}_{L^2(\mathbb{R}^d,\mu_k)}.
   \end{equation}
 \item Inversion formula. Let $f\in L^1(\mathbb{R}^d,\mu_k)$ be such that $\mathscr{F}_k(f)\in L^1(\mathbb{R}^d,\mu_k)$. Then
  \begin{equation}\label{eq:F_k_inversion_formula_L1}
   f(y)=\int_{\mathbb{R}^d}E_k(ix,y)\mathscr{F}_k(f)(x)\d\mu_k(x),\quad\mbox{a.e. }y\in\mathbb{R}^d.
  \end{equation}
  \item For $u\in L^1(\mu_k)\cap L^2(\mu_k)$, we have
\begin{equation}\label{eq:inverse_L1L2}
\mathscr{F}^{-1}_k(u)(z)=\int_{\mathbb{R}^d}E_k(i\xi,z)\,u(\xi)\d\mu_k(\xi),\quad \mbox{a.e. } z\in\mathbb{R}^d,
\end{equation}
where $\mathscr{F}^{-1}_k$ is the inverse of the isometric isomorphism $\mathscr{F}_k$ of $L^2(\mu_k)$.
\end{enumerate}
\end{theorem}

Following Thangavelu and Xu \cite{Th05}, the Dunkl translation operators $\tau_x$, $x\in\mathbb{R}^d$, are defined on $L^2(\mathbb{R}^d,\mu_k)$ by
\begin{equation}\label{eq:def_translation_Op}
\mathscr{F}_k(\tau_xf)(y)=E_k(ix,y)\mathscr{F}_k(f)(y),\quad y\in\mathbb{R}^d.
\end{equation}
For $k=0$, we get the ordinary translation $\tau_xf=f(x+\cdot)$, since $\mathscr{F}\lrp{f(x+\cdot)}(y)=e^{i\langle x,y\rangle}\mathscr{F}(f)(y)$. By \eqref{eq:ineq_Dunkl_kernel} and \eqref{eq:F_k_Plancherel}, relation \eqref{eq:def_translation_Op} defines $\tau_xf$ in $L^2(\mathbb{R}^d,\mu_k)$, and
\begin{equation}\label{eq:translation_bdd_L2_L2}
\norm{\tau_xf}_{L^2(\mathbb{R}^d,\mu_k)}\leq\norm{f}_{L^2(\mathbb{R}^d,\mu_k)},\quad f\in L^2(\mathbb{R}^d,\mu_k).
\end{equation}

\section{Dunkl--Hausdorff operators}\label{sec:Dunkl_Hausdorff_Op}

In this section we study the Dunkl--Hausdorff operator $H_{\phi}$ and its adjoint on the spaces $L^p(\mathbb{R}^d,\mu_k)$. The definition of $H_{\phi}$ involves only the dilations and the homogeneity \eqref{eq:homogeneity_mu_k} of $\mu_k$, and the Dunkl structure enters through the Dunkl transform, in Theorems \ref{theo:Fourier_Hausdorff} and \ref{theo:Fourier_Hausdorff_adjoint}.

 Let $f\in L^p(\mathbb{R}^d,\mu_k)$, for $1\leq p< \infty$ and $t>0$. Then the dilation function $f_t$ given by
 \begin{equation}\label{eq:def_dilatation_ft}
  f_t(x):=\frac{1}{t^{2\gamma+d}}f\left({x/t}\right),\quad x\in \mathbb{R}^d,
 \end{equation}
 satisfies, by \eqref{eq:homogeneity_mu_k},
\begin{equation}\label{eq:norm_Lp_dilatation}
\norm{f_t}_{L^p(\mathbb{R}^d,\mu_k)}= \frac{1}{t^{\lrp{2\gamma+d}\lrp{1-1/p}}}\norm{f}_{L^p(\mathbb{R}^d,\mu_k)}.
\end{equation}

Let $\phi$ be a measurable function on $\mathbb{R}_+$. For a measurable function $f$ on $\mathbb{R}^d$, we define the Dunkl--Hausdorff operator $H_{\phi}$ by
\begin{equation}\label{eq:def_Hausdorf_Op}
H_{\phi}f(x):=\int_{\mathbb{R}_+}f_t\lrp{x}\phi\lrp{t}\d t=\int_{\mathbb{R}_+}f\left({x/t}\right)\frac{\phi(t)}{t^{2\gamma+d}}\d t,
\end{equation}
at every point $x\in\mathbb{R}^d$ where this integral converges absolutely.

\begin{remark}\label{rqe:one_parameter}\rm
The operator $H_{\phi}$ is an average of $f$ over the scalar dilations $x\mapsto x/t$, $t>0$, and the integral in \eqref{eq:def_Hausdorf_Op} runs over the parameter $t$ of this one-parameter group, not over $\mathbb{R}^d$. In the Euclidean case, the multidimensional Hausdorff operators of \cite{Br02,Le07} are averages $\int\Phi(u)f\lrp{A(u)x}\d u$ over families of matrices $A(u)$, see also \cite{KL20,LM24}, and the one-dimensional averaging corresponds to the scalar matrices, as in \cite{An03}. In the Dunkl setting, the scalar dilations are distinguished by the relations
$$w_k(ty)=t^{2\gamma}w_k(y),\qquad E_k(tx,y)=E_k(x,ty),\quad t>0,$$
which give \eqref{eq:homogeneity_mu_k} and the relation $\mathscr{F}_k(f_t)=\mathscr{F}_k(f)(t\,\cdot)$ on which this paper rests, while for a general matrix $A$ the function $w_k\circ A$ is not a multiple of $w_k$ and $E_k(Ax,y)\neq E_k(x,A^{T}y)$. More precisely, it is shown in \cite[Appendix A]{LS-B} that, when the roots $\alpha$ with $k(\alpha)>0$ form an irreducible root system which spans $\mathbb{R}^d$, the matrices $A$ satisfying $w_k(Ay)=c_A\,w_k(y)$ and $E_k(Ax,y)=E_k(x,A^{T}y)$ are exactly the maps $\lambda h$, where $\lambda>0$ and $h$ belongs to the finite group of the orthogonal maps which preserve $\Re$ and $k$. Hence, up to a finite group, the scalar dilations are the only dilations which are compatible with the Dunkl structure, and the averaging over this finite group is studied in \cite{LS-B}. When the roots with $k(\alpha)>0$ form a reducible system, independent dilations of its irreducible components are also allowed, and on the orthogonal complement of its span every invertible matrix is allowed. Note also that an average over $u\in\mathbb{R}^d$ of the radial dilations $x\mapsto x/|u|$ reduces to \eqref{eq:def_Hausdorf_Op}. Indeed, if $\varsigma$ is the surface measure on the unit sphere $S^{d-1}$, polar coordinates give
$$\int_{\mathbb{R}^d}\Phi(u)\,f\lrp{x/\abs{u}}\d u=\int_{\mathbb{R}_+}f\lrp{x/r}\,r^{d-1}\lrp{\int_{S^{d-1}}\Phi(r\theta)\d\varsigma(\theta)}\d r=H_{\phi}f(x),$$
with $\phi(r):=r^{2\gamma+2d-1}\int_{S^{d-1}}\Phi(r\theta)\d\varsigma(\theta)$. Finally, in the coordinates $x=e^u\theta$, $u\in\mathbb{R}$, $\theta\in S^{d-1}$, the operator $H_{\phi}$ acts only on the radial variable $u$, as a convolution, see \eqref{eq:Mellin_convolution} below, which explains why the Mellin symbol of $H_{\phi}$, used in \cite{LS-B}, is a function of one real variable.
\end{remark}

Sufficient conditions for the boundedness of multidimensional Dunkl--Hausdorff operators on $L^p(\mathbb{R}^d,\mu_k)$ were given by Daher and Saadi in \cite{DS20}. We state the result in the form used below, and we include its short proof.

\begin{theorem}\label{theo:Hausdorff_Bdd_Lp}
Let $1\leq p<\infty$ and $\phi$ be a measurable function on $\mathbb{R}_+$ satisfying
\begin{equation}\label{eq:condition_C_phi_p}
C_{\phi,p}:=\int_{\mathbb{R}_+}\frac{|\phi(t)|}{t^{\lrp{2\gamma+d}\lrp{1-1/p}}}\d t<\infty.
\end{equation}
Then the Hausdorff operator $H_{\phi}$ is bounded on $L^p(\mathbb{R}^d,\mu_k)$ and we have
\begin{equation}\label{eq:bdd_Hausdorff_Lp}
\norm{H_{\phi}f}_{L^p(\mathbb{R}^d,\mu_k)}\leq C_{\phi,p}\norm{f}_{L^p(\mathbb{R}^d,\mu_k)}.
\end{equation}
\end{theorem}

\begin{proof}
Let $\phi$ be a measurable function on $\mathbb{R}_+$ satisfying the condition \eqref{eq:condition_C_phi_p},
and let $f\in L^p(\mathbb{R}^d,\mu_k)$, $1\leq p<\infty$.
By Minkowski's inequality for integrals, see \cite[page 194]{Fo99},  we have
\begin{eqnarray*}
 \norm{H_{\phi}f}_{L^p(\mathbb{R}^d,\mu_k)}&=& \lrc{\int_{\R^d} \abs{H_{\phi}f\lrp{x}}^p  \d \mu_k(x)}^{1/p}\\
 &\leq & \lrc{\int_{\R^d} \lrp{\int_{\mathbb{R}_+} \abs{f_t\lrp{x}}\abs{\phi\lrp{t}}
 \d t}^p  \d \mu_k(x)}^{1/p}\\
 &\leq & \int_{\mathbb{R}_+}\norm{f_t}_{L^p(\mathbb{R}^d,\mu_k)}\abs{\phi\lrp{t}} \d t\\
 &\leq& C_{\phi,p}\;\norm{f}_{L^p(\mathbb{R}^d,\mu_k)}.
\end{eqnarray*}
In particular, the integral in \eqref{eq:def_Hausdorf_Op} converges absolutely for almost every $x\in\mathbb{R}^d$, and the theorem is proved.
\end{proof}

The next proposition shows that Theorem \ref{theo:Hausdorff_Bdd_Lp} is sharp for nonnegative $\phi$. It is the multidimensional counterpart of rank-one results of Jain, Fiorenza and Jain \cite{Ja21}. For $f\geq0$, $H_{\phi}f$ is defined by \eqref{eq:def_Hausdorf_Op} as a function with values in $[0,\infty]$.

\begin{proposition}\label{prop:sharp_norms}
Let $1\leq p<\infty$ and let $\phi$ be nonnegative. Then
$$\sup\Big\{\norm{H_{\phi}f}_{L^p(\mathbb{R}^d,\mu_k)}:\ f\geq0,\ \norm{f}_{L^p(\mathbb{R}^d,\mu_k)}\leq1\Big\}=C_{\phi,p}.$$
In particular, $H_{\phi}$ is bounded on $L^p(\mathbb{R}^d,\mu_k)$ if and only if $C_{\phi,p}<\infty$, and then its norm is $C_{\phi,p}$.
\end{proposition}

\begin{proof}
Let $\varsigma$ be the surface measure on the unit sphere $S^{d-1}$ (the counting measure on $S^0=\{-1,1\}$ when $d=1$), and put $\varsigma_k:=c_kw_k\,\varsigma$, which is a finite measure on $S^{d-1}$. Since $w_k$ is homogeneous of degree $2\gamma$, polar coordinates give
$$\int_{\mathbb{R}^d}F\d\mu_k=\int_{S^{d-1}}\int_{\mathbb{R}_+}F(r\theta)\,r^{2\gamma+d-1}\d r\d\varsigma_k(\theta)$$
for every nonnegative measurable function $F$. Hence the map $U_p$ defined by $U_pf(\theta,u):=e^{(2\gamma+d)u/p}f(e^u\theta)$ is a positivity preserving isometry of $L^p(\mathbb{R}^d,\mu_k)$ onto the space $L^p(S^{d-1}\times\mathbb{R},\varsigma_k\otimes\d u)$. The change of variables $s=e^v$ in \eqref{eq:def_Hausdorf_Op} gives
\begin{equation}\label{eq:Mellin_convolution}
U_p(H_{\phi}f)(\theta,u)=\int_{\mathbb{R}}U_pf(\theta,u-v)\,K_p(v)\d v,\qquad K_p(v):=\phi(e^v)\,e^{v(1-(2\gamma+d)(1-{1/p}))},
\end{equation}
and $\int_{\mathbb{R}}K_p(v)\d v=C_{\phi,p}$. The upper bound is given by Theorem \ref{theo:Hausdorff_Bdd_Lp}. For the lower bound, let $0<A<R$ and $f_R:=U^{-1}_p\lrp{\mathbb{1}_{S^{d-1}\times[-R,R]}}$, so that $f_R\geq0$ and $\norm{f_R}^p_{L^p(\mathbb{R}^d,\mu_k)}=2R\,\varsigma_k(S^{d-1})$. Since $K_p\geq0$, relation \eqref{eq:Mellin_convolution} gives $U_p(H_{\phi}f_R)(\theta,u)\geq\int_{-A}^{A}K_p(v)\d v$ for $|u|\leq R-A$, hence
$$\frac{\norm{H_{\phi}f_R}_{L^p(\mathbb{R}^d,\mu_k)}}{\norm{f_R}_{L^p(\mathbb{R}^d,\mu_k)}}\geq\lrp{\frac{R-A}{R}}^{{1/p}}\int_{-A}^{A}K_p(v)\d v.$$
Letting $R\to\infty$ and then $A\to\infty$, we obtain $C_{\phi,p}$ as a lower bound, also when $C_{\phi,p}=\infty$.
\end{proof}
\begin{theorem}\label{theo:Fourier_Hausdorff}
 Let $\phi\in L^1(\mathbb{R}_+)$. Then for $f\in L^1(\mathbb{R}^d,\mu_k)$, we have
 $$\mathscr{F}_k(H_{\phi}f)(x)=\int_{\mathbb{R}_+}\mathscr{F}_k(f)(tx)\phi(t) \d t,\quad x \in \mathbb{R}^d.$$
\end{theorem}

\begin{proof}
Let $\phi\in L^{1}(\mathbb{R}_+)$, and let $f\in L^1(\mathbb{R}^d,\mu_k)$.
Then by \eqref{eq:def_Dunkl_transform} and \eqref{eq:def_Hausdorf_Op}, we have
\begin{align*}
\mathscr{F}_k(H_{\phi}f)(x) &= \int_{\mathbb{R}^d}H_{\phi}f(y)E_k(-ix,y)\d \mu_k(y)\\
&= \int_{\mathbb{R}^d}\left[\int_{\mathbb{R}_+}f_t\lrp{y}\phi\lrp{t}\d t\right]E_k(-ix,y)\d \mu_k(y).
\end{align*}
Since
$$\int_{\mathbb{R}^d}\int_{\mathbb{R}_+}\abs{f_t\lrp{y}}\abs{\phi\lrp{t}}\d t\d \mu_k(y)\leq \norm{f}_{L^{1}(\mathbb{R}^d,\mu_k)}\norm{\phi}_{L^{1}(\mathbb{R}_+)}<\infty,$$
by Fubini's theorem we obtain
$$\mathscr{F}_k(H_{\phi}f)(x)=\int_{\mathbb{R}_+}\mathscr{F}_k(f_t)(x)\phi(t)\d t,\quad x \in \mathbb{R}^d.$$
Now, the change of variables $y=tu$, relation \eqref{eq:homogeneity_mu_k} and relation \eqref{eq:kernel_symmetry} give
\begin{align}
\mathscr{F}_k(f_t)(x)&=\int_{\mathbb{R}^d}E_k(-ix,tu)f(u)\d\mu_k(u)\nonumber\\
&=\int_{\mathbb{R}^d}E_k(-itx,u)f(u)\d\mu_k(u)=\mathscr{F}_k(f)(tx),\quad x\in\mathbb{R}^d.\label{eq:fourier_of_dilation}
\end{align}
It follows that
\begin{equation*}
  \mathscr{F}_k(H_{\phi}f)(x)=\int_{\mathbb{R}_+}\mathscr{F}_k(f)(tx)\phi(t) \d t,\quad x \in \mathbb{R}^d.
 \end{equation*}
 This completes the proof of the theorem.
\end{proof}

In the next part of this section we define and study the adjoint operator $H^*_\phi$ of the Hausdorff operator $H_\phi$, establishing its boundedness on $L^p(\mathbb{R}^d,\mu_k)$, $1\leq p<\infty$, and its relationship with the Dunkl transform $\msf$.

Let $f,g\in L^2(\mathbb{R}^d,\mu_k)$, and let $\phi$ be a measurable function on $\mathbb{R}_+$ satisfying $C_{\phi,2}<\infty$. We define the adjoint operator $H^{\ast}_{\phi}$ by the relation $$\int_{\mathbb{R}^d}H^{\ast}_{\phi}f(x)\overline{g(x)}\d \mu_k(x)=\int_{\mathbb{R}^d}f(x)\overline{H_{\phi}g(x)}\d \mu_k(x).$$

\begin{theorem}\label{theo:Hausdorff_adjoint_formula}
Let $f\in L^2(\mathbb{R}^d,\mu_k)$, and let $\phi$ be a measurable function on $\mathbb{R}_+$ satisfying $C_{\phi,2}<\infty$. Then
\begin{equation}\label{eq:H_phi_Adjoint_Hausdorff}
H^{\ast}_{\phi}f(x)=\int_{\mathbb{R}_+}f(tx)\overline{\phi(t)}\d t.
\end{equation}
\end{theorem}
 \begin{proof}
 Let $f,g\in L^2(\mathbb{R}^d,\mu_k)$, and let $\phi$ be a measurable function on $\mathbb{R}_+$ satisfying $C_{\phi,2}<\infty$. From \eqref{eq:def_Hausdorf_Op} and Fubini's theorem we have
\begin{align*}
\int_{\mathbb{R}^d}f(x)\overline{H_{\phi}g(x)}\d \mu_k(x)
&=\int_{\mathbb{R}^d}f(x)\left[\int_{\mathbb{R}_+}\overline{g_t(x)}\overline{\phi(t)}\d t\right]\d \mu_k(x)\\
&=\int_{\mathbb{R}_+}\left[\int_{\mathbb{R}^d}f(x)\overline{g_t(x)}\d \mu_k(x)\right]\overline{\phi(t)}\d t\\&
=\int_{\mathbb{R}_+}\left[\int_{\mathbb{R}^d}f(tx)\overline{g(x)}\d \mu_k(x)\right]\overline{\phi(t)}\d t.
\end{align*}
Using \eqref{eq:norm_Lp_dilatation}, this calculation is justified by the fact that
$$\int_{\mathbb{R}_+}\int_{\mathbb{R}^d}|f(x)||g_t(x)|\d\mu_k(x)|\phi(t)|\d t\leq C_{\phi,2}\norm{f}_{L^2(\mathbb{R}^d,\mu_k)}\norm{g}_{L^2(\mathbb{R}^d,\mu_k)}<\infty.$$
Then according to Fubini's theorem we obtain
\begin{align*}
\int_{\mathbb{R}^d}f(x)\overline{H_{\phi}g(x)}\d \mu_k(x)
&=\int_{\mathbb{R}^d}\left[\int_{\mathbb{R}_+}f(tx)\overline{\phi(t)}\d t\right]\overline{g(x)}\d \mu_k(x)\\
&=\int_{\mathbb{R}^d}H^{\ast}_{\phi}f(x)\overline{g(x)}\d \mu_k(x),
\end{align*}
where
$$H^{\ast}_{\phi}f(x)=\int_{\mathbb{R}_+}f(tx)\overline{\phi(t)}\d t.$$
This calculation is justified by the fact that
$$\int_{\mathbb{R}_+}\int_{\mathbb{R}^d}|f(tx)||g(x)|\d \mu_k(x)|\phi(t)|\d t\leq C_{\phi,2}\norm{f}_{L^2(\mathbb{R}^d,\mu_k)}\norm{g}_{L^2(\mathbb{R}^d,\mu_k)}<\infty.$$
This completes the proof of the theorem.
 \end{proof}

\begin{remark}\label{rqe:Hausdorff_Adjoint_Bdd_Lp}\rm
Let $1\leq p<\infty$, and let $\phi$ be a measurable function on $\mathbb{R}_+$ such that
$$C^*_{\phi,p}:=\int_{\mathbb{R}_+}\frac{|\phi(t)|}{t^{(2\gamma+d)/p}}\d t<\infty.$$
Since $\norm{f(t\,\cdot)}_{L^p(\mathbb{R}^d,\mu_k)}=t^{-(2\gamma+d)/p}\norm{f}_{L^p(\mathbb{R}^d,\mu_k)}$ by \eqref{eq:homogeneity_mu_k}, the proof of \Cref{theo:Hausdorff_Bdd_Lp} shows that the operator $H^*_\phi$ given by \eqref{eq:H_phi_Adjoint_Hausdorff} is bounded on $L^p(\mathbb{R}^d,\mu_k)$, and
\begin{equation}\label{eq:bdd_adjoint_Hausdorff_Lp}
\norm{H^*_\phi f}_{L^p\lrp{\R^d,\mu_k}}\leq C^*_{\phi,p}\norm{f}_{L^p\lrp{\R^d,\mu_k}}.
\end{equation}
For $1<p<\infty$, we have $C^*_{\phi,p}=C_{\phi,p'}$, where $p'=\frac{p}{p-1}$.
Moreover, if $\phi$ is nonnegative, the change of variables $s=e^v$ in \eqref{eq:H_phi_Adjoint_Hausdorff} gives, with the notation of the proof of Proposition \ref{prop:sharp_norms},
$$U_p(H^{\ast}_{\phi}f)(\theta,u)=\int_{\mathbb{R}}U_pf(\theta,u+v)\,K^{\ast}_p(v)\d v,\qquad K^{\ast}_p(v):=\phi(e^v)\,e^{v(1-{\lrp{2\gamma+d}/p})},$$
and $\int_{\mathbb{R}}K^{\ast}_p(v)\d v=C^{\ast}_{\phi,p}$. The proof of Proposition \ref{prop:sharp_norms} then shows that $H^{\ast}_{\phi}$ is bounded on $L^p(\mathbb{R}^d,\mu_k)$ if and only if $C^{\ast}_{\phi,p}<\infty$, and that its norm is $C^{\ast}_{\phi,p}$.
\end{remark}

Let $\psi$ be a measurable function on $\mathbb{R}_+$ such that $C^*_{\psi,1}<\infty$. Then, for every bounded measurable function $u$ on $\mathbb{R}^d$, the integral \eqref{eq:def_Hausdorf_Op} which defines $H_{\psi}u(x)$ converges absolutely for every $x\in\mathbb{R}^d$, and $|H_{\psi}u(x)|\leq C^*_{\psi,1}\sup|u|$. In the next theorem, this is applied to $\psi=\overline{\phi}$ and to $u=\mathscr{F}_k(f)$, $f\in L^1(\mathbb{R}^d,\mu_k)$, which is continuous and bounded, see \eqref{eq:F_k_L1_bound}.

\begin{theorem}\label{theo:Fourier_Hausdorff_adjoint}
Let $\phi$ be a measurable function on $\mathbb{R}_+$ satisfying
\begin{equation}\label{eq:condition_C_phi_infty}
C^*_{\phi,1} := \int_{\mathbb{R}_+} \frac{|\phi(t)|}{t^{2\gamma+d}}\d t < \infty.
\end{equation}
Then, on $L^1(\mathbb{R}^d,\mu_k)$, the Dunkl--Hausdorff operator and its adjoint satisfy
$$\msf  \circ H_\phi^* = H_{\overline{\phi}} \circ \msf,$$
so that for every $f \in L^1(\mathbb{R}^d,\mu_k)$,
$$\msf (H_\phi^* f)(x) = \int_{\mathbb{R}_+} \msf (f)\left({x/t}\right) \frac{\overline{\phi(t)}}{t^{2\gamma+d}} \d t, \quad x \in \mathbb{R}^d.$$
\end{theorem}
\begin{proof}
Let $\phi$ be a measurable function on $\mathbb{R}_+$ satisfying the condition \eqref{eq:condition_C_phi_infty}, and let $f\in L^1(\mathbb{R}^d,\mu_k)$.
Then by \eqref{eq:H_phi_Adjoint_Hausdorff}, we have
\begin{align*}
\msf (H^{\ast}_{\phi}f)(x) &= \int_{\mathbb{R}^d}H^{\ast}_{\phi}f(y)E_k(-ix,y)\d \mu_k(y)\\
&= \int_{\mathbb{R}^d}\left[\int_{\mathbb{R}_+}f(ty)\overline{\phi(t)}\d t\right]E_k(-ix,y)\d \mu_k(y).
\end{align*}
Since
$$\int_{\mathbb{R}^d}\int_{\mathbb{R}_+}|f(ty)||\phi(t)|\d t\d \mu_k(y)\leq C^*_{\phi,1}\norm{f}_{L^{1}(\mathbb{R}^d,\mu_k)}<\infty,$$
by Fubini's theorem we obtain
$$\msf (H^{\ast}_{\phi}f)(x)=\int_{\mathbb{R}_+}\msf (f)\lrp{{x/t}}\frac{\overline{\phi(t)}}{t^{2\gamma+d}}\d t,\quad x \in \mathbb{R}^d.$$
The theorem is proved.
 \end{proof}

The next lemma collects the properties of $H_{\phi}$ and $H^{\ast}_{\phi}$ on $L^2(\mu_k)$ which are used in the sequel. In what follows, we never use a group law for the operators $\tau_x$, nor their boundedness on $L^p(\mu_k)$ for $p\neq2$.

\begin{lemma}\label{lem:L2_structure}
Let $\phi$ satisfy $C_{\phi,2}<\infty$, and let $f\in L^2(\mu_k)$.
\begin{enumerate}[label=(\roman*)]
\item The maps $s\mapsto f_s$ and $s\mapsto f(s\,\cdot)$ are continuous from $\mathbb{R}_+$ into $L^2(\mu_k)$, and
\begin{equation}\label{eq:Bochner}
H_{\phi}f=\int_{\mathbb{R}_+}\phi(s)\,f_s\d s,\qquad H^{\ast}_{\phi}f=\int_{\mathbb{R}_+}\overline{\phi(s)}\,f(s\,\cdot)\d s,
\end{equation}
where the integrals converge absolutely as $L^2(\mu_k)$-valued (Bochner) integrals.
\item We have $\mathscr{F}_k(H_{\phi}f)=H^{\ast}_{\overline{\phi}}\lrp{\mathscr{F}_k(f)}$ and $\mathscr{F}_k(H^{\ast}_{\phi}f)=H_{\overline{\phi}}\lrp{\mathscr{F}_k(f)}$.
\item For every $x\in\mathbb{R}^d$, we have $\tau_x(H_{\phi}f)=\int_{\mathbb{R}_+}\phi(s)\,(\tau_{x/s}f)_s\d s$.
\item For $s>0$ and $x\in\mathbb{R}^d$, we have
\begin{equation}\label{eq:dilation_translation}
\mathscr{F}_k(f_s)=\mathscr{F}_k(f)(s\,\cdot),\qquad \mathscr{F}_k\lrp{f(s\,\cdot)}=\lrp{\mathscr{F}_k(f)}_s,\qquad \tau_x(f_s)=\lrp{\tau_{x/s}f}_s.
\end{equation}
\end{enumerate}
\end{lemma}

\begin{proof}
\begin{enumerate}[label=(\roman*)]
 \item If $h$ is a continuous function with compact support, then $s\mapsto h_s$ is continuous from $\mathbb{R}_+$ into $L^2(\mu_k)$ by Lebesgue's dominated convergence theorem. Since $\norm{f_s-h_s}=s^{-(2\gamma+d)/2}\norm{f-h}$ by \eqref{eq:norm_Lp_dilatation}, and since the continuous functions with compact support are dense in $L^2(\mu_k)$, the map $s\mapsto f_s$ is continuous. The same argument applies to $s\mapsto f(s\,\cdot)=s^{-(2\gamma+d)}f_{1/s}$. As $\norm{\phi(s)f_s}=|\phi(s)|\,s^{-(2\gamma+d)/2}\norm{f}$, we have $\int_{\mathbb{R}_+}\norm{\phi(s)f_s}\d s=C_{\phi,2}\norm{f}$, so that the first integral in \eqref{eq:Bochner} converges absolutely. Let $F$ be its value. For $h\in L^2(\mu_k)$, Fubini's theorem, justified as in the proof of Theorem \ref{theo:Hausdorff_adjoint_formula}, gives
$$\langle F,h\rangle=\int_{\mathbb{R}_+}\phi(s)\int_{\mathbb{R}^d}f_s(x)\overline{h(x)}\d\mu_k(x)\d s=\int_{\mathbb{R}^d}H_{\phi}f(x)\overline{h(x)}\d\mu_k(x),$$
hence $F=H_{\phi}f$. The second integral is treated in the same way, with $\|f(s\,\cdot)\|=s^{-(2\gamma+d)/2}\norm{f}$.
 \item  Since $\mathscr{F}_k$ is bounded on $L^2(\mu_k)$, it commutes with Bochner integrals. By (i) and \eqref{eq:dilation_translation}, we get
$$\mathscr{F}_k(H_{\phi}f)=\int_{\mathbb{R}_+}\phi(s)\,\mathscr{F}_k(f)(s\,\cdot)\d s=H^{\ast}_{\overline{\phi}}\lrp{\mathscr{F}_k(f)},$$
where (i) has been applied to $\mathscr{F}_k(f)$ and $\overline{\phi}$, since $C_{\overline{\phi},2}=C_{\phi,2}$. Similarly, $\mathscr{F}_k(H^{\ast}_{\phi}f)=\int_{\mathbb{R}_+}\overline{\phi(s)}\lrp{\mathscr{F}_k(f)}_s\d s=H_{\overline{\phi}}\lrp{\mathscr{F}_k(f)}$.
 \item This follows from (i), the boundedness of $\tau_x$ on $L^2(\mu_k)$ given by \eqref{eq:translation_bdd_L2_L2}, and \eqref{eq:dilation_translation}.
 \item For $f\in L^1(\mu_k)\cap L^2(\mu_k)$ the first relation is \eqref{eq:fourier_of_dilation}. By \eqref{eq:norm_Lp_dilatation} and \eqref{eq:F_k_Plancherel}, the maps $f\mapsto\mathscr{F}_k(f_s)$ and $f\mapsto\mathscr{F}_k(f)(s\,\cdot)$ are bounded on $L^2(\mu_k)$, with norm $s^{-(2\gamma+d)/2}$, hence the first relation holds on $L^2(\mu_k)$. The second one follows from the first one, since $f(s\,\cdot)=s^{-(2\gamma+d)}f_{1/s}$. Finally, by \eqref{eq:def_translation_Op}, the first relation and \eqref{eq:kernel_symmetry}, we have
$$\mathscr{F}_k\lrp{\tau_x(f_s)}(\xi)=E_k(ix,\xi)\,\mathscr{F}_k(f)(s\xi)=E_k\lrp{ix/s,s\xi}\mathscr{F}_k(f)(s\xi)=\mathscr{F}_k\lrp{(\tau_{x/s}f)_s}(\xi),$$
and the injectivity of $\mathscr{F}_k$ on $L^2(\mu_k)$ gives the last relation.
\end{enumerate}

\end{proof}

\begin{remark}\label{rqe:sharp_norms}\rm
By Proposition \ref{prop:sharp_norms}, for nonnegative $\phi$ the condition $C_{\phi,2}<\infty$, which is assumed in Lemma \ref{lem:L2_structure} and in the $L^2$ results of \Cref{sec:Dunkl_Wigner,sec:Goldstein}, is necessary for $H_{\phi}$ to be bounded on $L^2(\mu_k)$. For a complex valued $\phi$, the norm of $H_{\phi}$ on $L^2(\mu_k)$ may be strictly smaller than $C_{\phi,2}$, see \cite{LS-B}.
\end{remark}

\begin{example}[Dunkl--Hardy type operators]\label{ex:Hardy_a}\rm
Let $a\in\mathbb{R}$. If we take
$$\phi(t)=\frac{1}{t^a}\mathbb{1}_{(1,\infty)}(t),$$
we obtain the operator denoted by $\mathcal{H}_{k,a}$ and defined by
$$\mathcal{H}_{k,a}f(x):=\int_1^{\infty}f\lrp{x/t}\frac{\d t}{t^{2\gamma+d+a}},\quad x\in\mathbb{R}^d.$$
For $a=1$, this is the Dunkl--Hardy operator $\mathcal{H}_k:=\mathcal{H}_{k,1}$. Let $1\leq p\leq \infty$. By a direct computation,
$$C_{\phi,p}=\int_1^{\infty}\frac{\d t}{t^{a+(2\gamma+d)(1-{1/p})}}=\frac{p}{(a-1)p+(2\gamma+d)(p-1)}\quad\mbox{if }(a-1)p+(2\gamma+d)(p-1)>0,$$
and $C_{\phi,p}=\infty$ otherwise. Hence, by Theorem \ref{theo:Hausdorff_Bdd_Lp}, if $(a-1)p+(2\gamma+d)(p-1)>0$, then
$$\norm{\mathcal{H}_{k,a}f}_{L^p(\mathbb{R}^d,\mu_k)}\leq\frac{p}{(a-1)p+(2\gamma+d)(p-1)}\norm{f}_{L^p(\mathbb{R}^d,\mu_k)}.$$
The adjoint operator of $\mathcal{H}_{k,a}$ is given by
$$\mathcal{H}^{\ast}_{k,a}f(x)=\int_1^{\infty}f(tx)\frac{\d t}{t^a},\quad x\in\mathbb{R}^d,$$
and $C^{\ast}_{\phi,p}=\frac{p}{(a-1)p+2\gamma+d}$ if $(a-1)p+2\gamma+d>0$, $C^{\ast}_{\phi,p}=\infty$ otherwise. Then, by Remark \ref{rqe:Hausdorff_Adjoint_Bdd_Lp}, if $(a-1)p+2\gamma+d>0$,
$$\norm{\mathcal{H}^{\ast}_{k,a}f}_{L^p(\mathbb{R}^d,\mu_k)}\leq\frac{p}{(a-1)p+2\gamma+d}\norm{f}_{L^p(\mathbb{R}^d,\mu_k)}.$$
For $a=1$, we obtain $\norm{\mathcal{H}_kf}_{L^p(\mathbb{R}^d,\mu_k)}\leq\frac{p}{(2\gamma+d)(p-1)}\norm{f}_{L^p(\mathbb{R}^d,\mu_k)}$ for $1<p\leq \infty$, and $\norm{\mathcal{H}^{\ast}_kf}_{L^p(\mathbb{R}^d,\mu_k)}\leq\frac{p}{2\gamma+d}\norm{f}_{L^p(\mathbb{R}^d,\mu_k)}$ for $1\leq p<\infty$. By Proposition \ref{prop:sharp_norms} and Remark \ref{rqe:Hausdorff_Adjoint_Bdd_Lp}, these constants are the norms of $\mathcal{H}_{k,a}$ and $\mathcal{H}^{\ast}_{k,a}$ on $L^p(\mathbb{R}^d,\mu_k)$, and these operators are unbounded when the corresponding constant is infinite.
\end{example}

\section{The Dunkl--Wigner transform and Dunkl--Hausdorff operators}\label{sec:Dunkl_Wigner}

In this section we study the Dunkl--Wigner transform introduced by Soltani in \cite{So15}, for which uncertainty principles were obtained in \cite{So16}, and we compute the Dunkl--Wigner transform of the Hausdorff means $H_{\phi}f$ and $H^{\ast}_{\phi}f$. In this section and in the next one we write $L^p(\mu_k)$ for $L^p(\mathbb{R}^d,\mu_k)$, $\norm{\;}_{L^2(\mu_k)}$  for the norm of $L^2(\mu_k)$, and $\tilde{f}(x):=f(-x)$ for a function $f$ on $\mathbb{R}^d$. The letter $\phi$ always denotes a measurable function on $\mathbb{R}_+$.

\subsection{The Dunkl--Wigner transform}

Following \cite{So15}, for $f,g\in L^2(\mu_k)$ we define the Dunkl--Wigner transform by
\begin{equation}\label{eq:Wigner_def}
\mathscr{V}_k(f,g)(x,y):=\int_{\mathbb{R}^d}f(t)\,\tau_xg(-t)\,E_k(-iy,t)\d\mu_k(t),\quad (x,y)\in\mathbb{R}^d\times\mathbb{R}^d.
\end{equation}
In \cite[relation (3.1)]{So15} this transform is introduced for $f,g\in\mathcal{S}(\mathbb{R}^d)$. For $f,g\in L^2(\mu_k)$ the integral \eqref{eq:Wigner_def} converges absolutely, since $\norm{\tau_xg(-\,\cdot)}_{L^2(\mu_k)}=\norm{\tau_xg}_{L^2(\mu_k)}\leq\norm{g}_{L^2(\mu_k)}$ by \eqref{eq:translation_bdd_L2_L2} and the invariance of $\mu_k$ under $t\mapsto-t$, and since $|E_k(-iy,t)|\leq1$ by \eqref{eq:ineq_Dunkl_kernel}. Moreover, as in \cite[relation (3.2)]{So15},
\begin{equation}\label{eq:Wigner_Fourier}
\mathscr{V}_k (f,g)(x,\cdot)=\mathscr{F}_k\lrp{f\,\widetilde{\tau_xg}},\quad x\in\mathbb{R}^d,
\end{equation}
where $f\,\widetilde{\tau_xg}\in L^1(\mu_k)$.

\begin{remark}\label{rqe:Wigner_k0}\rm
For $k=0$ we have $\d\mu_0(t)=(2\pi)^{-d/2}\d t$, $\tau_xg(-t)=g(x-t)$ and $E_0(-iy,t)=e^{-i\langle y,t\rangle}$, so that
\begin{align*}
\mathscr{V}_0(f,g)(x,y)&=(2\pi)^{-d/2}\int_{\mathbb{R}^d}f(t)\,g(x-t)\,e^{-i\langle y,t\rangle}\d t\\
&=(2\pi)^{-d/2}\int_{\mathbb{R}^d}f(t)\,\overline{h(t-x)}\,e^{-i\langle y,t\rangle}\d t,\qquad h:=\overline{\tilde{g}}.
\end{align*}
This is the classical short-time Fourier transform of $f$ with respect to the window $h$. Moreover, the change of variables $t=x+u/2$ shows that the cross-Wigner distribution
$$W(f,h)(x,y):=\int_{\mathbb{R}^d}f\lrp{x+\frac{u}{2}}\,\overline{h\lrp{x-\frac{u}{2}}}\,e^{-i\langle u,y\rangle}\d u$$
satisfies
$$W(f,h)(x,y)=2^d(2\pi)^{d/2}e^{2i\langle x,y\rangle}\,\mathscr{V}_0(f,\overline{h})(2x,2y).$$
Hence, for $k=0$, the short-time Fourier transform and the cross-Wigner distribution are both obtained from $\mathscr{V}_0$ by elementary operations. In \cite[Section 3]{So15}, $\mathscr{V}_k$ is called the Fourier--Wigner transform associated with the Dunkl operators. Note also that $\mathscr{V}_k $ is bilinear.
\end{remark}

By \cite[Proposition 3.1 (ii)]{So15}, the function $\mathscr{V}_k(f,g)$ is bounded by $\norm{f}_{L^2(\mu_k)}\,\norm{g}_{L^2(\mu_k)}$, and it belongs to $L^2(\mu_k\otimes\mu_k)$ with norm at most $\norm{f}_{L^2(\mu_k)}\,\norm{g}_{L^2(\mu_k)}$. The following proposition gives the exact value of this norm.

\begin{proposition}\label{prop:Wigner_basic}
Let $f,g\in L^2(\mu_k)$.
\begin{enumerate}[label=(\roman*)]
\item The function $\mathscr{V}_k (f,g)$ is continuous on $\mathbb{R}^d\times\mathbb{R}^d$ and $|\mathscr{V}_k (f,g)(x,y)|\leq\norm{f}_{L^2(\mu_k)}\,\norm{g}_{L^2(\mu_k)}$. For fixed $(x,y)$, the maps $f\mapsto\mathscr{V}_k (f,g)(x,y)$ and $g\mapsto\mathscr{V}_k (f,g)(x,y)$ are bounded linear forms on $L^2(\mu_k)$, of norms at most $\norm{g}_{L^2(\mu_k)}$ and $\norm{f}_{L^2(\mu_k)}$ respectively.
\item The function $\mathscr{V}_k (f,g)$ belongs to $L^2(\mu_k\otimes\mu_k)$, and
\begin{equation}\label{eq:Wigner_energy}
\norm{\mathscr{V}_k (f,g)}^2_{L^2(\mu_k\otimes\mu_k)}=\int_{\mathbb{R}^d}\int_{\mathbb{R}^d}|f(t)|^2\,|E_k(-i\xi,t)|^2\,|\mathscr{F}_k(g)(\xi)|^2\d\mu_k(\xi)\d\mu_k(t).
\end{equation}
In particular, $\norm{\mathscr{V}_k (f,g)}_{L^2(\mu_k\otimes\mu_k)}\leq\norm{f}_{L^2(\mu_k)}\,\norm{g}_{L^2(\mu_k)}$, with equality when $k=0$.
\end{enumerate}
\end{proposition}

\begin{proof}
(i) The bound and the linearity have been explained after \eqref{eq:Wigner_def}. By \eqref{eq:def_translation_Op} and \eqref{eq:F_k_Plancherel},
$$\norm{\tau_{x'}g-\tau_xg}_{L^2(\mu_k)}^2=\int_{\mathbb{R}^d}|E_k(ix',\xi)-E_k(ix,\xi)|^2\,|\mathscr{F}_k(g)(\xi)|^2\d\mu_k(\xi),$$
which tends to $0$ as $x'\to x$ by Lebesgue's dominated convergence theorem. Hence
\begin{align*}
|\mathscr{V}_k (f,g)(x',y')-\mathscr{V}_k (f,g)(x,y)|&\leq\norm{f}_{L^2(\mu_k)}\,\norm{\tau_{x'}g-\tau_xg}_{L^2(\mu_k)}\\
&\quad+\Big|\int_{\mathbb{R}^d}f(t)\,\tau_xg(-t)\lrp{E_k(-iy',t)-E_k(-iy,t)}\d\mu_k(t)\Big|,
\end{align*}
and the last integral tends to $0$ as $y'\to y$, again by Lebesgue's dominated convergence theorem.

(ii) Assume first that $\mathscr{F}_k(g)\in L^1(\mu_k)$. For $x\in\mathbb{R}^d$, the function $E_k(ix,\cdot)\mathscr{F}_k(g)$ belongs to $L^1(\mu_k)\cap L^2(\mu_k)$ by \eqref{eq:ineq_Dunkl_kernel}. Hence, by \eqref{eq:def_translation_Op}, \eqref{eq:inverse_L1L2} and \eqref{eq:kernel_symmetry},
$$\tau_xg(z)=\int_{\mathbb{R}^d}E_k(ix,\xi)\,E_k(iz,\xi)\,\mathscr{F}_k(g)(\xi)\d\mu_k(\xi),\quad\mbox{a.e. }z\in\mathbb{R}^d.$$
Since a modification of $\tau_xg$ on a $\mu_k$-null set does not change \eqref{eq:Wigner_def}, we may take the right-hand side as the value of $\tau_xg(z)$ for all $(x,z)\in\mathbb{R}^d\times\mathbb{R}^d$. Then, by \eqref{eq:ineq_Dunkl_kernel} and Lebesgue's dominated convergence theorem, the function $(x,z)\mapsto\tau_xg(z)$ is continuous and bounded by $\norm{\mathscr{F}_k(g)}_{L^1(\mu_k)}$, and clearly $\tau_xg(z)=\tau_zg(x)$. In particular, $f\,\widetilde{\tau_xg}\in L^1(\mu_k)\cap L^2(\mu_k)$ for every $x$, and \eqref{eq:Wigner_Fourier} and \eqref{eq:F_k_Plancherel} give
$$\int_{\mathbb{R}^d}|\mathscr{V}_k (f,g)(x,y)|^2\d\mu_k(y)=\int_{\mathbb{R}^d}|f(t)|^2\,|\tau_xg(-t)|^2\d\mu_k(t),\quad x\in\mathbb{R}^d.$$
Integrating with respect to $x$, Tonelli's theorem and the relation $\tau_xg(-t)=\tau_{-t}g(x)$ give
$$\norm{\mathscr{V}_k (f,g)}^2_{L^2(\mu_k\otimes\mu_k)}=\int_{\mathbb{R}^d}|f(t)|^2\,\norm{\tau_{-t}g}^2_{L^2(\mu_k)}\d\mu_k(t).$$
Finally, by \eqref{eq:def_translation_Op}, \eqref{eq:F_k_Plancherel} and \eqref{eq:kernel_symmetry}, we have
$$\norm{\tau_{-t}g}^2_{L^2(\mu_k)}=\int_{\mathbb{R}^d}|E_k(-i\xi,t)|^2\,|\mathscr{F}_k(g)(\xi)|^2\d\mu_k(\xi),$$
and \eqref{eq:Wigner_energy} follows.

In the general case, let $g_n\in L^2(\mu_k)$ be defined by $\mathscr{F}_k(g_n):=\mathbb{1}_{B(0,n)}\mathscr{F}_k(g)$. Then $\mathscr{F}_k(g_n)\in L^1(\mu_k)$ and $g_n\to g$ in $L^2(\mu_k)$. By the first part applied to $g_n-g_m$, \eqref{eq:ineq_Dunkl_kernel} and \eqref{eq:F_k_Plancherel},
$$\norm{\mathscr{V}_k (f,g_n)-\mathscr{V}_k (f,g_m)}_{L^2(\mu_k\otimes\mu_k)}\leq\norm{f}_{L^2(\mu_k)}\,\norm{g_n-g_m}_{L^2(\mu_k)},$$
so that $(\mathscr{V}_k (f,g_n))_n$ converges in $L^2(\mu_k\otimes\mu_k)$. By (i), it also converges pointwise to $\mathscr{V}_k (f,g)$. Therefore $\mathscr{V}_k (f,g)\in L^2(\mu_k\otimes\mu_k)$, and \eqref{eq:Wigner_energy} follows by letting $n\to\infty$, using the monotone convergence theorem in the right-hand side. The inequality is a consequence of \eqref{eq:Wigner_energy}, \eqref{eq:ineq_Dunkl_kernel} and \eqref{eq:F_k_Plancherel}, and for $k=0$ we have $|E_0(-i\xi,t)|=1$.
\end{proof}

In the rank-one case with $k>0$, the inequality of Proposition \ref{prop:Wigner_basic} is strict for all nonzero $f$ and $g$, so that $\mathscr{V}_k $ satisfies no Moyal identity.
\begin{remark}\label{rqe:rank_one}\rm
The inequality $\norm{\mathscr{V}_k(f,g)}_{L^2(\mu_k\otimes\mu_k)}\leq\norm{f}_{L^2(\mu_k)}\norm{g}_{L^2(\mu_k)}$ is strict for all nonzero $f,g\in L^2(\mu_k)$ in the following two cases, so that $\mathscr{V}_k$ satisfies no Moyal identity there.

\begin{enumerate}[label=(\alph*)]
 \item Rank one, that is $d=1$, $\Re=\{\pm\sqrt{2}\}$, $G=\{\pm1\}$ and $k>0$. Put $\kappa:=k-\frac{1}{2}$ and let $j_{\kappa}(u):=\Gamma(\kappa+1)\sum_{n=0}^{\infty}\frac{(-1)^n}{n!\,\Gamma(n+\kappa+1)}\lrp{\frac{u}{2}}^{2n}$ be the normalized Bessel function. According to \cite[Example 2.1]{Ro03}, we have $E_k(z,y)=j_{\kappa}(izy)+\frac{zy}{2\kappa+2}\,j_{\kappa+1}(izy)$ for $z,y\in\mathbb{C}$, hence
 $$E_k(-ix,y)=j_{\kappa}(xy)-i\,\frac{xy}{2\kappa+2}\,j_{\kappa+1}(xy),\quad x,y\in\mathbb{R}.$$
 Since $j_{\kappa}'(u)=-\frac{u}{2\kappa+2}\,j_{\kappa+1}(u)$, we get $|E_k(-ix,y)|^2=\Phi_{\kappa}(xy)$, where $\Phi_{\kappa}(u):=j_{\kappa}(u)^2+j_{\kappa}'(u)^2$. By the Bessel equation $j_{\kappa}''(u)+\frac{2\kappa+1}{u}\,j_{\kappa}'(u)+j_{\kappa}(u)=0$, $u\neq0$, we have $\Phi_{\kappa}'(u)=-\frac{2(2\kappa+1)}{u}\,j_{\kappa}'(u)^2$ for $u\neq0$. As $2\kappa+1=2k>0$ and the real zeros of the entire function $j_{\kappa}'$ are isolated, $\Phi_{\kappa}$ is strictly decreasing on $[0,\infty)$. Since $\Phi_{\kappa}$ is even and $\Phi_{\kappa}(0)=1$, we deduce that $|E_k(-ix,y)|<1$ whenever $xy\neq0$.
 \item $\Re=\{\pm\sqrt{2}\,e_j:\ j=1,\ldots,d\}$, so that $G=\mathbb{Z}^d_2$, with multiplicities $k_1,\ldots,k_d>0$. Here $E_k(x,y)=\prod_{j=1}^dE_{k_j}(x_j,y_j)$, since $\mathscr{D}_j$ acts only on the variable $y_j$ and the system which defines $E_k$ in \Cref{sec:Dunkl_Harmonics} has a unique analytic solution. Hence, by (a) and \eqref{eq:ineq_Dunkl_kernel}, $|E_k(-i\xi,t)|<1$ as soon as $\xi_jt_j\neq0$ for some $j$.
\end{enumerate}

In both cases, $|E_k(-i\xi,t)|<1$ outside a $\mu_k\otimes\mu_k$-null set, and $(t,\xi)\mapsto|f(t)|^2|\mathscr{F}_k(g)(\xi)|^2$ is positive on a set of positive measure. Therefore the strict inequality follows from \eqref{eq:Wigner_energy} and \eqref{eq:F_k_Plancherel}.
\end{remark}

\subsection{Dilations and Hausdorff operators}

For $s>0$ we put $\delta_s(x,y):=(x/s,sy)$, $(x,y)\in\mathbb{R}^d\times\mathbb{R}^d$. Since $\mu_k$ is homogeneous of degree $2\gamma+d$, the map $\delta_s$ preserves the measure $\mu_k\otimes\mu_k$.

\begin{lemma}\label{lem:Wigner_dilation}
Let $f,g\in L^2(\mu_k)$, $s>0$ and $(x,y)\in\mathbb{R}^d\times\mathbb{R}^d$. Then
\begin{enumerate}[label=(\roman*)]
\item $\mathscr{V}_k (f_s,g_s)(x,y)=s^{-(2\gamma+d)}\,\mathscr{V}_k (f,g)(x/s,sy)$,
\item $\mathscr{V}_k (f_s,g)(x,y)=\mathscr{V}_k (f,g\lrp{s\cdot})(x/s,sy)$,
\item $\mathscr{V}_k \lrp{f(s\,\cdot),g}(x,y)=\mathscr{V}_k (f,g_s)(sx,y/s)$,
\item $\mathscr{V}_k (f,g_s)(x,y)=\mathscr{V}_k \lrp{f(s\,\cdot),g}(x/s,sy)$,
\item $\mathscr{V}_k \lrp{f,g(s\,\cdot)}(x,y)=\mathscr{V}_k (f_s,g)(sx,y/s)$.
\end{enumerate}
In particular, $\norm{\mathscr{V}_k (f_s,g_s)}_{L^2(\mu_k\otimes\mu_k)}=s^{-(2\gamma+d)}\norm{\mathscr{V}_k (f,g)}_{L^2(\mu_k\otimes\mu_k)}$.
\end{lemma}

\begin{proof}

(i) By \eqref{eq:dilation_translation}, $\tau_x(g_s)(-t)=s^{-(2\gamma+d)}\tau_{x/s}g(-t/s)$ for a.e. $t$. Using the change of variables $t=su$, the homogeneity \eqref{eq:homogeneity_mu_k} of $\mu_k$ and the relation $E_k(-iy,su)=E_k(-isy,u)$ given by \eqref{eq:kernel_symmetry}, we obtain
\begin{align*}
\mathscr{V}_k (f_s,g_s)(x,y)&=s^{-(2\gamma+d)}\int_{\mathbb{R}^d}f(u)\,\tau_{x/s}g(-u)\,E_k(-isy,u)\d\mu_k(u)\\
&=s^{-(2\gamma+d)}\,\mathscr{V}_k (f,g)\lrp{\lrp{x/s},sy}.
\end{align*}
Relation (ii) follows from (i) applied to $f$ and $g_{1/s}$, since $(g_{1/s})_s=g$. Replacing $s$ by $1/s$ in (ii) and using $f_{1/s}=s^{2\gamma+d}f(s\,\cdot)$, we get (iii), and (iv) is (iii) at the point $(x/s,sy)$. Finally, (ii) at the point $(sx,y/s)$ gives (v), since $s^{-(2\gamma+d)}g_{1/s}=g(s\,\cdot)$. The last assertion follows from (i), since $\delta_s$ preserves $\mu_k\otimes\mu_k$.
\end{proof}

For $k=0$, relation (i) is the usual behaviour of the short-time Fourier transform when the function and the window are dilated simultaneously. We can now state the main result of this section.

\begin{theorem}\label{theo:Wigner_Hausdorff}
Let $\phi$ satisfy $C_{\phi,2}<\infty$, and let $f,g\in L^2(\mu_k)$. Then, for all $(x,y)\in\mathbb{R}^d\times\mathbb{R}^d$,
\begin{align}
\mathscr{V}_k (H_{\phi}f,g)(x,y)&=\int_{\mathbb{R}_+}\mathscr{V}_k (f,g\lrp{s\cdot})\lrp{{x/s},sy}\phi(s)\d s,\label{eq:Wigner_H}\\
\mathscr{V}_k (f,H_{\phi}g)(x,y)&=\int_{\mathbb{R}_+}\mathscr{V}_k \lrp{f(s\,\cdot),g}\lrp{\lrp{x/s},sy}\phi(s)\d s,\label{eq:Wigner_window_H}\\
\mathscr{V}_k (H^{\ast}_{\phi}f,g)(x,y)&=\int_{\mathbb{R}_+}\mathscr{V}_k (f,g_s)\lrp{sx,{y/s}}\overline{\phi(s)}\d s,\label{eq:Wigner_Hstar}\\
\mathscr{V}_k (f,H^{\ast}_{\phi}g)(x,y)&=\int_{\mathbb{R}_+}\mathscr{V}_k (f_s,g)\lrp{sx,{y/s}}\overline{\phi(s)}\d s.\label{eq:Wigner_window_Hstar}
\end{align}
The four integrals converge absolutely, and the modulus of each of them is at most $C_{\phi,2}\norm{f}_{L^2(\mu_k)}\,\norm{g}_{L^2(\mu_k)}$.
\end{theorem}

\begin{proof}
By Lemma \ref{lem:L2_structure} (i), $H_{\phi}f=\int_{\mathbb{R}_+}\phi(s)f_s\d s$ as a Bochner integral in $L^2(\mu_k)$. By Proposition \ref{prop:Wigner_basic} (i), $h\mapsto\mathscr{V}_k (h,g)(x,y)$ is a bounded linear form on $L^2(\mu_k)$, hence it commutes with this integral, and
$$\mathscr{V}_k (H_{\phi}f,g)(x,y)=\int_{\mathbb{R}_+}\phi(s)\,\mathscr{V}_k (f_s,g)(x,y)\d s.$$
Then \eqref{eq:Wigner_H} follows from Lemma \ref{lem:Wigner_dilation} (ii), since $s^{-(2\gamma+d)}g_{1/s}=g(s\,\cdot)$. Moreover, by Proposition \ref{prop:Wigner_basic} (i) and \eqref{eq:norm_Lp_dilatation},
$$\int_{\mathbb{R}_+}|\phi(s)|\,|\mathscr{V}_k (f_s,g)(x,y)|\d s\leq\norm{g}_{L^2(\mu_k)}\int_{\mathbb{R}_+}|\phi(s)|\,\norm{f_s}_{L^2(\mu_k)}\d s=C_{\phi,2}\norm{f}_{L^2(\mu_k)}\,\norm{g}_{L^2(\mu_k)}.$$
The proof of \eqref{eq:Wigner_Hstar} is the same, with $H^{\ast}_{\phi}f=\int_{\mathbb{R}_+}\overline{\phi(s)}f(s\,\cdot)\d s$, Lemma \ref{lem:Wigner_dilation} (iii) and $\norm{f(s\,\cdot)}_{L^2(\mu_k)}=s^{-(2\gamma+d)/2}\norm{f}_{L^2(\mu_k)}$. For \eqref{eq:Wigner_window_H} and \eqref{eq:Wigner_window_Hstar} we use the linear form $h\mapsto\mathscr{V}_k (f,h)(x,y)$, the representations of $H_{\phi}g$ and $H^{\ast}_{\phi}g$ given by Lemma \ref{lem:L2_structure} (i), and Lemma \ref{lem:Wigner_dilation} (iv) and (v).
\end{proof}

\begin{remark}\label{rqe:Wigner_window}\rm
As in the Euclidean case $k=0$, the dilation acting on one of the two functions is transferred to the other one, which explains the dilated windows $g(s\,\cdot)$ and $g_s$ in \eqref{eq:Wigner_H} and \eqref{eq:Wigner_Hstar}. By Proposition \ref{prop:sharp_norms}, for nonnegative $\phi$ the condition $C_{\phi,2}<\infty$ is necessary for $H_{\phi}f$ to belong to $L^2(\mu_k)$ for every $f\in L^2(\mu_k)$, hence it is the natural hypothesis in Theorem \ref{theo:Wigner_Hausdorff}.
\end{remark}

Since the family $(g_a)_{a>0}$ is stable under the dilations, Theorem \ref{theo:Wigner_Hausdorff} takes a closed form in the variables $(a,x,y)\in\mathbb{R}_+\times\mathbb{R}^d\times\mathbb{R}^d$. In these variables, $H_{\phi}$ acts as the Hausdorff operator associated with the dilations $(a,x,y)\mapsto(a/s,x/s,sy)$.

\begin{corollary}\label{cor:Wigner_scale}
Let $\phi$ satisfy $C_{\phi,2}<\infty$, and let $f,g\in L^2(\mu_k)$. Then, for all $a>0$ and $(x,y)\in\mathbb{R}^d\times\mathbb{R}^d$,
\begin{align}
\mathscr{V}_k (H_{\phi}f,g_a)(x,y)&=\int_{\mathbb{R}_+}\mathscr{V}_k (f,g_a\lrp{s\cdot})\lrp{{x/s},sy}\phi(s)\d s,\label{eq:Wigner_scale_H}\\
\mathscr{V}_k (H^{\ast}_{\phi}f,g_a)(x,y)&=\int_{\mathbb{R}_+}\mathscr{V}_k (f,g_{as})\lrp{sx,{y/s}}\overline{\phi(s)}\d s.\label{eq:Wigner_scale_Hstar}
\end{align}
\end{corollary}

\begin{proof}
Relations \eqref{eq:Wigner_scale_H} and \eqref{eq:Wigner_scale_Hstar} are \eqref{eq:Wigner_H} and \eqref{eq:Wigner_Hstar} applied to $g_a$, since $(g_a)_s=g_{as}$. Moreover, since $g_a(s\,\cdot)=s^{-(2\gamma+d)}g_{a/s}$, relation \eqref{eq:Wigner_scale_H} can be written as
$$\mathscr{V}_k (H_{\phi}f,g_a)(x,y)=\int_{\mathbb{R}_+}\mathscr{V}_k (f,g_{a/s})\lrp{{x/s},sy}\frac{\phi(s)}{s^{2\gamma+d}}\d s,$$
which is the Hausdorff operator associated with the dilations $(a,x,y)\mapsto(a/s,x/s,sy)$.
\end{proof}

\begin{remark}\label{rqe:Wigner_wavelet}\rm
Let $f,g\in L^2(\mu_k)$, $a>0$ and $b\in\mathbb{R}^d$. By \eqref{eq:Wigner_def} and since $E_k(0,t)=1$, we have
$$\mathscr{V}_k (f,g_a)(b,0)=\int_{\mathbb{R}^d}f(t)\,\tau_bg_a(-t)\d\mu_k(t),$$
which is the Dunkl wavelet transform of $f$ with respect to $g$ at the point $(a,b)$, see \cite{Da20} in rank one and \cite{LS-B}. Hence, taking $y=0$ in \eqref{eq:Wigner_scale_H} and \eqref{eq:Wigner_scale_Hstar}, we obtain the Dunkl wavelet transforms of $H_{\phi}f$ and of $H^{\ast}_{\phi}f$ in terms of the Dunkl wavelet transform of $f$, and these relations hold for every $g\in L^2(\mu_k)$, without any admissibility condition on $g$.
\end{remark}

For radial windows, the inversion formula of \cite[Theorem 3.4]{So15} gives a relation between the marginals of $\mathscr{V}_k (H_{\phi}f,g)$ and $\mathscr{V}_k (f,g)$. We denote by $L^1_{\rm rad}(\mu_k)$ the subspace of radial functions in $L^1(\mu_k)$.

\begin{corollary}\label{cor:Wigner_marginal}
Let $g\in L^1_{\rm rad}(\mu_k)\cap L^2(\mu_k)$ with $c:=\int_{\mathbb{R}^d}g\d\mu_k\neq0$, and let $f\in L^1(\mu_k)\cap L^2(\mu_k)$.
\begin{enumerate}[label=(\roman*)]
\item If $\int_{\mathbb{R}_+}|\phi(t)|\lrp{1+t^{-(2\gamma+d)/2}}\d t<\infty$, then for every $y\in\mathbb{R}^d$,
\begin{align*}
\int_{\mathbb{R}^d}\mathscr{V}_k (H_{\phi}f,g)(x,y)\d\mu_k(x)&=c\int_{\mathbb{R}_+}\mathscr{F}_k(f)(ty)\,\phi(t)\d t\\
&=\int_{\mathbb{R}_+}\phi(t)\lrp{\int_{\mathbb{R}^d}\mathscr{V}_k (f,g)(x,ty)\d\mu_k(x)}\d t.
\end{align*}
\item If $\int_{\mathbb{R}_+}|\phi(t)|\lrp{t^{-(2\gamma+d)}+t^{-(2\gamma+d)/2}}\d t<\infty$, then for every $y\in\mathbb{R}^d$,
\begin{align*}
\int_{\mathbb{R}^d}\mathscr{V}_k (H^{\ast}_{\phi}f,g)(x,y)\d\mu_k(x)&=c\int_{\mathbb{R}_+}\mathscr{F}_k(f)\lrp{{y/t}}\frac{\overline{\phi(t)}}{t^{2\gamma+d}}\d t\\
&=\int_{\mathbb{R}_+}\frac{\overline{\phi(t)}}{t^{2\gamma+d}}\lrp{\int_{\mathbb{R}^d}\mathscr{V}_k (f,g)\lrp{x,{y/t}}\d\mu_k(x)}\d t.
\end{align*}
\end{enumerate}
\end{corollary}

\begin{proof}
(i) The hypothesis means that $C_{\phi,1}+C_{\phi,2}<\infty$, hence $H_{\phi}f\in L^1(\mu_k)\cap L^2(\mu_k)$ by Theorem \ref{theo:Hausdorff_Bdd_Lp}. By \cite[Theorem 3.4]{So15} applied to $H_{\phi}f$, and by Theorem \ref{theo:Fourier_Hausdorff},
$$\int_{\mathbb{R}^d}\mathscr{V}_k (H_{\phi}f,g)(x,y)\d\mu_k(x)=c\,\mathscr{F}_k(H_{\phi}f)(y)=c\int_{\mathbb{R}_+}\mathscr{F}_k(f)(ty)\,\phi(t)\d t,$$
and the second equality follows from \cite[Theorem 3.4]{So15} applied to $f$ at the point $ty$. (ii) The hypothesis means that $C^{\ast}_{\phi,1}+C^{\ast}_{\phi,2}<\infty$, and the proof is the same, using Remark \ref{rqe:Hausdorff_Adjoint_Bdd_Lp} and Theorem \ref{theo:Fourier_Hausdorff_adjoint}.
\end{proof}

\begin{remark}\rm
For $k=0$, the translation invariance of the Lebesgue measure shows that the relations of Corollary \ref{cor:Wigner_marginal} hold for every $g\in L^1(\mathbb{R}^d)\cap L^2(\mathbb{R}^d)$ with $\int_{\mathbb{R}^d}g\neq0$. In the Dunkl setting, the proof of \cite[Theorem 3.4]{So15} uses the identity $\int_{\mathbb{R}^d}\tau_xg\lrp{y}\d\mu_k\lrp{y}=\int_{\mathbb{R}^d}g\lrp{y}\d\mu_k\lrp{y}$, which is established in \cite[Proposition 2.2 (ii)]{So15} for radial functions in $L^1(\mu_k)$. For the kernel $\phi(t)=t^{-a}\mathbb{1}_{(1,\infty)}(t)$ of Example \ref{ex:Hardy_a}, the hypothesis of (i) is satisfied if and only if $a>1$, and the hypothesis of (ii) if and only if $a+\lrp{2\gamma+d}/{2}>1$, which gives the corresponding relations for $\mathcal{H}_{k,a}$ and $\mathcal{H}^{\ast}_{k,a}$. In particular, (ii) applies to the adjoint $\mathcal{H}^{\ast}_k$ of the Dunkl--Hardy operator.
\end{remark}

\begin{remark}\rm
Let $1<p\leq2$ and $q:=p/(p-1)$. For $f\in L^q(\mu_k)$ and a radial function $g\in L^p(\mu_k)$, \cite[Proposition 3.1 (iii)]{So15} gives $\norm{\mathscr{V}_k (f,g)}_{\infty}\leq\norm{f}_{L^q(\mu_k)}\norm{g}_{L^p(\mu_k)}$, where $\mathscr{V}_k (f,g)$ is defined by \eqref{eq:Wigner_def}, $\tau_x$ being extended to the radial functions of $L^p(\mu_k)$ by \cite[Proposition 2.2 (i)]{So15}. Combined with Theorem \ref{theo:Hausdorff_Bdd_Lp} and Remark \ref{rqe:Hausdorff_Adjoint_Bdd_Lp}, this gives
$$\norm{\mathscr{V}_k (H_{\phi}f,g)}_{\infty}\leq C_{\phi,q}\norm{f}_{L^q(\mu_k)}\norm{g}_{L^p(\mu_k)},\qquad\norm{\mathscr{V}_k (H^{\ast}_{\phi}f,g)}_{\infty}\leq C^{\ast}_{\phi,q}\norm{f}_{L^q(\mu_k)}\norm{g}_{L^p(\mu_k)}.$$
\end{remark}

\section{Parseval--Goldstein relations and Dunkl--Hausdorff operators}\label{sec:Goldstein}

In this section we consider the Parseval--Goldstein type relation for the Dunkl transform established by Soltani and Ammari in \cite{SoAm25}, and we derive the corresponding relations for the operators $H_{\phi}$ and $H^{\ast}_{\phi}$. In this relation one of the two functions is integrated with respect to the Lebesgue measure. We shall see that this produces, in the Hausdorff operators, a weight $t^{-2\gamma}$ which disappears for $k=0$. We keep the notation of \Cref{sec:Dunkl_Wigner}, and we denote by $L^p(\mathbb{R}^d)$ the Lebesgue spaces with respect to the Lebesgue measure.

\subsection{The transform \texorpdfstring{$\mathscr{F}^{\sharp}_k$}{Fk sharp}}

For $g\in L^1(\mathbb{R}^d)$, we put
\begin{equation}\label{eq:Fsharp_def}
\mathscr{F}^{\sharp}_k(g)(y):=\int_{\mathbb{R}^d}E_k(-ix,y)\,g(x)\d x,\quad y\in\mathbb{R}^d.
\end{equation}
In \cite{SoAm25}, the transform $c_kw_k\mathscr{F}^{\sharp}_k$ is considered and denoted by $\mathscr{F}^{\ast}_k$. We remove the factor $c_kw_k$, so that $\mathscr{F}^{\sharp}_k(g)$ is a bounded function and, in the relations below, the functions on $\mathbb{R}^d$ which are not integrated with respect to the Lebesgue measure are integrated with respect to $\mu_k$. We use the symbol $\sharp$ since $\mathscr{F}^{\sharp}_k$ is not the adjoint of $\mathscr{F}_k$ on $L^2(\mu_k)$, which is $\mathscr{F}^{-1}_k$. By \eqref{eq:ineq_Dunkl_kernel}, we have
\begin{equation}\label{eq:Fsharp_bound}
|\mathscr{F}^{\sharp}_k(g)(y)|\leq\norm{g}_{L^1(\mathbb{R}^d)},\quad y\in\mathbb{R}^d.
\end{equation}
We also consider the multiplication operator $M_kh:=c_kw_k\,h$, the measure $\d\mu^{-1}_k(y):=\frac{\d y}{c_kw_k(y)}$ of \cite{SoAm25}, the spaces $L^p_{\sharp}:=L^p\lrp{\mathbb{R}^d,(c_kw_k)^{1-p}\d y}$, $1\leq p<\infty$, so that $L^1_{\sharp}=L^1(\mathbb{R}^d)$ and $L^2_{\sharp}=L^2(\mu^{-1}_k)$, the dilations $g^{[t]}(x):=t^{-d}g(x/t)$, $t>0$, which preserve the norm of $L^1(\mathbb{R}^d)$, and the operators
\begin{equation}\label{eq:Lebesgue_Hausdorff}
\mathbf{H}_{\phi}g(x):=\int_{\mathbb{R}_+}g\lrp{x/t}\frac{\phi(t)}{t^d}\d t,\qquad H^{\sharp}_{\phi}g(x):=\int_{\mathbb{R}_+}g(tx)\frac{\phi(t)}{t^{2\gamma}}\d t,
\end{equation}
whenever these integrals converge absolutely. For $k=0$, we have $\mathbf{H}_{\phi}=H_{\phi}$ and $H^{\sharp}_{\phi}=H^{\ast}_{\overline{\phi}}$.

\begin{lemma}\label{lem:transport}
\begin{enumerate}[label=(\roman*)]
\item For $1\leq p<\infty$, $M_k$ is an isometry of $L^p(\mu_k)$ onto $L^p_{\sharp}$. In particular, $M_k$ maps $L^1(\mu_k)$ onto $L^1(\mathbb{R}^d)$ and $L^2(\mu_k)$ onto $L^2(\mu^{-1}_k)$.
\item We have $\mathbf{H}_{\phi}=M_kH_{\phi}M^{-1}_k$ and $H^{\sharp}_{\phi}=M_kH^{\ast}_{\overline{\phi}}M^{-1}_k$. Consequently, for $1\leq p<\infty$, $\mathbf{H}_{\phi}$ is bounded on $L^p_{\sharp}$ with norm at most $C_{\phi,p}$ if $C_{\phi,p}<\infty$, and $H^{\sharp}_{\phi}$ is bounded on $L^p_{\sharp}$ with norm at most $C^{\ast}_{\phi,p}$ if $C^{\ast}_{\phi,p}<\infty$.
\item Let $1\leq p<\infty$, let $p'$ be the conjugate exponent of $p$, let $f\in L^p(\mu_k)$, and let $u$ be a measurable function such that $M^{-1}_ku\in L^{p'}(\mu_k)$. If $C_{\phi,p}<\infty$, then
$$\int_{\mathbb{R}^d}H_{\phi}f(y)\,u(y)\d y=\int_{\mathbb{R}^d}f(y)\,H^{\sharp}_{\phi}u(y)\d y,$$
and if $C^{\ast}_{\phi,p}<\infty$, then
$$\int_{\mathbb{R}^d}H^{\ast}_{\phi}f(y)\,u(y)\d y=\int_{\mathbb{R}^d}f(y)\,\mathbf{H}_{\overline{\phi}}u(y)\d y,$$
all the integrals being absolutely convergent.
\item For $g\in L^1(\mathbb{R}^d)$, $t>0$ and $y\in\mathbb{R}^d$, we have
\begin{equation}\label{eq:Fsharp_dilation}
\mathscr{F}^{\sharp}_k(g^{[t]})(y)=\mathscr{F}^{\sharp}_k(g)(ty),\qquad\mathscr{F}^{\sharp}_k\lrp{g(t\,\cdot)}(y)=t^{-d}\mathscr{F}^{\sharp}_k(g)\lrp{{y/t}}.
\end{equation}
Consequently, $\mathscr{F}^{\sharp}_k(\mathbf{H}_{\phi}g)=H^{\ast}_{\overline{\phi}}\lrp{\mathscr{F}^{\sharp}_k(g)}$ if $\phi\in L^1(\mathbb{R}_+)$, and $\mathscr{F}^{\sharp}_k(H^{\sharp}_{\phi}g)=H_{\phi}\lrp{\mathscr{F}^{\sharp}_k(g)}$ if $C^{\ast}_{\phi,1}<\infty$.
\item For $g\in L^1(\mathbb{R}^d)$, we have $M^{-1}_kg\in L^1(\mu_k)$ and $\mathscr{F}^{\sharp}_k(g)=\mathscr{F}_k(M^{-1}_kg)$. Hence the restriction of $\mathscr{F}^{\sharp}_k$ to $L^1(\mathbb{R}^d)\cap L^2(\mu^{-1}_k)$ extends uniquely to a unitary operator of $L^2(\mu^{-1}_k)$ onto $L^2(\mu_k)$, still denoted by $\mathscr{F}^{\sharp}_k$, and $\mathscr{F}^{\sharp}_k=\mathscr{F}_kM^{-1}_k$ on $L^2(\mu^{-1}_k)$.
\end{enumerate}
\end{lemma}

\begin{proof}
(i) This is clear, since $\int_{\mathbb{R}^d}|c_kw_kh|^p(c_kw_k)^{1-p}\d y=\int_{\mathbb{R}^d}|h|^p\,c_kw_k\d y$.

(ii) Since $w_k$ is homogeneous of degree $2\gamma$, we have
$$M_kH_{\phi}M^{-1}_ku(y)=\int_{\mathbb{R}_+}\frac{w_k(y)}{w_k(y/t)}\,u\lrp{{y/t}}\frac{\phi(t)}{t^{2\gamma+d}}\d t=\mathbf{H}_{\phi}u(y)$$
and
$$M_kH^{\ast}_{\overline{\phi}}M^{-1}_ku(y)=\int_{\mathbb{R}_+}\frac{w_k(y)}{w_k(ty)}\,u(ty)\,\phi(t)\d t=H^{\sharp}_{\phi}u(y).$$
The norm estimates follow from (i), Theorem \ref{theo:Hausdorff_Bdd_Lp} and Remark \ref{rqe:Hausdorff_Adjoint_Bdd_Lp}, knowing that $C^{\ast}_{\overline{\phi},p}=C^{\ast}_{\phi,p}$.

(iii) Put $v:=M^{-1}_ku\in L^{p'}(\mu_k)$. By Fubini's theorem and the change of variables $x=ty$, we get
\begin{align*}
\int_{\mathbb{R}^d}H_{\phi}f\,u\d y&=\int_{\mathbb{R}^d}H_{\phi}f\,v\d\mu_k=\int_{\mathbb{R}_+}\phi(t)\int_{\mathbb{R}^d}f(y)\,v(ty)\d\mu_k(y)\d t\\
&=\int_{\mathbb{R}^d}f\,H^{\ast}_{\overline{\phi}}v\d\mu_k=\int_{\mathbb{R}^d}f\,H^{\sharp}_{\phi}u\d y,
\end{align*}
where the last equality follows from (ii). The use of Fubini's theorem is justified by H\"older's inequality and \eqref{eq:norm_Lp_dilatation}, which give
$$\int_{\mathbb{R}_+}\int_{\mathbb{R}^d}|\phi(t)|\,|f_t(x)|\,|v(x)|\d\mu_k(x)\d t\leq C_{\phi,p}\norm{f}_{L^p(\mu_k)}\norm{v}_{L^{p'}(\mu_k)}.$$
The second relation is obtained in the same way, with the change of variables $x=y/t$ and $\norm{f(t\,\cdot)}_{L^p(\mu_k)}=t^{-(2\gamma+d)/p}\norm{f}_{L^p(\mu_k)}$.

(iv) By \eqref{eq:Fsharp_def}, the change of variables $x=tu$ and \eqref{eq:kernel_symmetry},
$$\mathscr{F}^{\sharp}_k(g^{[t]})(y)=\int_{\mathbb{R}^d}E_k(-itu,y)\,g(u)\d u=\int_{\mathbb{R}^d}E_k(-iu,ty)\,g(u)\d u=\mathscr{F}^{\sharp}_k(g)(ty),$$
and the change of variables $x=u/t$ gives in the same way $\mathscr{F}^{\sharp}_k\lrp{g(t\,\cdot)}(y)=t^{-d}\mathscr{F}^{\sharp}_k(g)(y/t)$. If $\phi\in L^1(\mathbb{R}_+)$, then $\mathbf{H}_{\phi}g=\int_{\mathbb{R}_+}\phi(t)\,g^{[t]}\d t$ with $\int_{\mathbb{R}_+}\int_{\mathbb{R}^d}|\phi(t)|\,|g^{[t]}(x)|\d x\d t=\norm{\phi}_{L^1(\mathbb{R}_+)}\norm{g}_{L^1(\mathbb{R}^d)}$, and Fubini's theorem together with \eqref{eq:Fsharp_dilation} gives
$$\mathscr{F}^{\sharp}_k(\mathbf{H}_{\phi}g)(y)=\int_{\mathbb{R}_+}\mathscr{F}^{\sharp}_k(g)(ty)\,\phi(t)\d t=H^{\ast}_{\overline{\phi}}\lrp{\mathscr{F}^{\sharp}_k(g)}(y).$$
Similarly, if $C^{\ast}_{\phi,1}<\infty$, then $\int_{\mathbb{R}_+}\int_{\mathbb{R}^d}|\phi(t)|\,t^{-2\gamma}|g(tx)|\d x\d t=C^{\ast}_{\phi,1}\norm{g}_{L^1(\mathbb{R}^d)}$, and
$$\mathscr{F}^{\sharp}_k(H^{\sharp}_{\phi}g)(y)=\int_{\mathbb{R}_+}\phi(t)\,t^{-2\gamma}\,t^{-d}\,\mathscr{F}^{\sharp}_k(g)\lrp{{y/t}}\d t=H_{\phi}\lrp{\mathscr{F}^{\sharp}_k(g)}(y).$$
In both cases, the right-hand sides converge absolutely for every $y\in\mathbb{R}^d$, by \eqref{eq:Fsharp_bound}.

(v) By (i), $h:=M^{-1}_kg\in L^1(\mu_k)$. By \eqref{eq:kernel_symmetry}, we have $E_k(-ix,y)=E_k(x,-iy)=E_k(-iy,x)$, hence
$$\mathscr{F}^{\sharp}_k(g)(y)=\int_{\mathbb{R}^d}E_k(-iy,x)\,h(x)\d\mu_k(x)=\mathscr{F}_k(h)(y),\quad y\in\mathbb{R}^d.$$
The other assertions follow from (i) and \eqref{eq:F_k_Plancherel}, since the Dunkl transform of $L^2(\mu_k)$ is given by \eqref{eq:def_Dunkl_transform} on $L^1(\mu_k)\cap L^2(\mu_k)$, and since $M_k\lrp{C_c(\mathbb{R}^d)}$, which is contained in $L^1(\mathbb{R}^d)\cap L^2(\mu^{-1}_k)$, is dense in $L^2(\mu^{-1}_k)$.
\end{proof}

By Lemma \ref{lem:transport} (v), $\mathscr{F}^{\sharp}_k$ is an isometry of $L^2(\mu^{-1}_k)$ onto $L^2(\mu_k)$. Since $M_k$ is an isometry of $L^2(\mu_k)$ onto $L^2(\mu^{-1}_k)$, this recovers the isometry property of $\mathscr{F}^{\ast}_k=M_k\mathscr{F}^{\sharp}_k$ stated in \cite[Section 3]{SoAm25}.

\begin{remark}\label{rqe:Fsharp_symmetry}\rm
By Lemma \ref{lem:transport} (v), with $h:=M^{-1}_kg$, the relation \eqref{eq:Goldstein} below is equivalent to the multiplication formula $\int_{\mathbb{R}^d}\mathscr{F}_k(f)\,h\d\mu_k=\int_{\mathbb{R}^d}f\,\mathscr{F}_k(h)\d\mu_k$. This remark is not used in the sequel.
\end{remark}

\subsection{Parseval--Goldstein relations}

\begin{theorem}\label{theo:Goldstein}
\begin{enumerate}[label=(\roman*)]
\item \textup{(See \cite[Theorem 3.1]{SoAm25})} For $f\in L^1(\mu_k)$ and $g\in L^1(\mathbb{R}^d)$, we have
\begin{equation}\label{eq:Goldstein}
\int_{\mathbb{R}^d}\mathscr{F}_k(f)(x)\,g(x)\d x=\int_{\mathbb{R}^d}f(y)\,\mathscr{F}^{\sharp}_k(g)(y)\d\mu_k(y).
\end{equation}
\item For $f\in L^2(\mu_k)$ and $g\in L^2(\mu^{-1}_k)$, the two integrals in \eqref{eq:Goldstein} converge absolutely and \eqref{eq:Goldstein} holds, $\mathscr{F}^{\sharp}_k$ being the operator of Lemma \ref{lem:transport} (v).
\end{enumerate}
\end{theorem}

\begin{proof}
(i) By \eqref{eq:ineq_Dunkl_kernel}, we have $\int_{\mathbb{R}^d}\int_{\mathbb{R}^d}|E_k(-ix,y)\,f(y)\,g(x)|\d\mu_k(y)\d x\leq\norm{f}_{L^1(\mu_k)}\norm{g}_{L^1(\mathbb{R}^d)}$, and \eqref{eq:Goldstein} follows from \eqref{eq:def_Dunkl_transform}, \eqref{eq:Fsharp_def} and Fubini's theorem.

(ii) By the Cauchy--Schwarz inequality, \eqref{eq:F_k_Plancherel} and Lemma \ref{lem:transport} (i), we have
$$\int_{\mathbb{R}^d}|\mathscr{F}_k(f)\,g|\d x=\int_{\mathbb{R}^d}|\mathscr{F}_k(f)|\,|M^{-1}_kg|\d\mu_k\leq\norm{f}_{L^2(\mu_k)}\,\norm{g}_{L^2(\mu^{-1}_k)},$$
and similarly, by Lemma \ref{lem:transport} (v), $\int_{\mathbb{R}^d}|f\,\mathscr{F}^{\sharp}_k(g)|\d\mu_k\leq\norm{f}_{L^2(\mu_k)}\,\norm{\mathscr{F}^{\sharp}_k(g)}_{L^2(\mu_k)}=\norm{f}_{L^2(\mu_k)}\,\norm{g}_{L^2(\mu^{-1}_k)}$. Hence both sides of \eqref{eq:Goldstein} are continuous bilinear forms on $L^2(\mu_k)\times L^2(\mu^{-1}_k)$. By (i), they coincide on the dense subset $\lrp{L^1(\mu_k)\cap L^2(\mu_k)}\times\lrp{L^1(\mathbb{R}^d)\cap L^2(\mu^{-1}_k)}$, and therefore everywhere.
\end{proof}

The following theorem gives the Parseval--Goldstein relations for the Dunkl--Hausdorff operators and their adjoints. For $f\in L^1(\mu_k)$ and $g\in L^1(\mathbb{R}^d)$, we put
\begin{equation}\label{eq:Lambda_def}
\Lambda_{f,g}(t):=\int_{\mathbb{R}^d}\mathscr{F}_k(f)(tx)\,g(x)\d x,\quad t>0.
\end{equation}
By \eqref{eq:F_k_L1_bound} and Lebesgue's dominated convergence theorem, $\Lambda_{f,g}$ is continuous on $\mathbb{R}_+$ and $|\Lambda_{f,g}(t)|\leq\norm{f}_{L^1(\mu_k)}\norm{g}_{L^1(\mathbb{R}^d)}$. Moreover, the change of variables $u=tx$, Theorem \ref{theo:Goldstein} (i) applied to $f$ and $g^{[t]}$, and \eqref{eq:Fsharp_dilation} give
\begin{equation}\label{eq:Lambda_Fsharp}
\Lambda_{f,g}(t)=\int_{\mathbb{R}^d}\mathscr{F}_k(f)(u)\,g^{[t]}(u)\d u=\int_{\mathbb{R}^d}f(y)\,\mathscr{F}^{\sharp}_k(g)(ty)\d\mu_k(y),\quad t>0.
\end{equation}

\begin{theorem}\label{theo:Goldstein_Hausdorff_L1}
Let $f\in L^1(\mu_k)$ and $g\in L^1(\mathbb{R}^d)$.
\begin{enumerate}[label=(\roman*)]
\item If $\phi\in L^1(\mathbb{R}_+)$, then
\begin{equation}\label{eq:Goldstein_H}
\int_{\mathbb{R}^d}H_{\phi}f(y)\,\mathscr{F}^{\sharp}_k(g)(y)\d\mu_k(y)=\int_{\mathbb{R}_+}\Lambda_{f,g}(t)\,\phi(t)\d t.
\end{equation}
\item If $C^{\ast}_{\phi,1}<\infty$, then
\begin{equation}\label{eq:Goldstein_Hstar}
\int_{\mathbb{R}^d}H^{\ast}_{\phi}f(y)\,\mathscr{F}^{\sharp}_k(g)(y)\d\mu_k(y)=\int_{\mathbb{R}_+}\Lambda_{f,g}\lrp{1/t}\frac{\overline{\phi(t)}}{t^{2\gamma+d}}\d t.
\end{equation}
\end{enumerate}
All the integrals converge absolutely.
\end{theorem}

\begin{proof}
(i) By \eqref{eq:norm_Lp_dilatation} with $p=1$ and \eqref{eq:Fsharp_bound}, we have
$$\int_{\mathbb{R}_+}\int_{\mathbb{R}^d}|f_t(y)|\,|\phi(t)|\,|\mathscr{F}^{\sharp}_k(g)(y)|\d\mu_k(y)\d t\leq\norm{\phi}_{L^1(\mathbb{R}_+)}\norm{f}_{L^1(\mu_k)}\norm{g}_{L^1(\mathbb{R}^d)}<\infty.$$
Hence, by \eqref{eq:def_Hausdorf_Op}, Fubini's theorem, the change of variables $y=tu$ and relation \eqref{eq:homogeneity_mu_k}, we get
\begin{align*}
\int_{\mathbb{R}^d}H_{\phi}f(y)\,\mathscr{F}^{\sharp}_k(g)(y)\d\mu_k(y)&=\int_{\mathbb{R}_+}\left[\int_{\mathbb{R}^d}f_t(y)\,\mathscr{F}^{\sharp}_k(g)(y)\d\mu_k(y)\right]\phi(t)\d t\\
&=\int_{\mathbb{R}_+}\left[\int_{\mathbb{R}^d}f(u)\,\mathscr{F}^{\sharp}_k(g)(tu)\d\mu_k(u)\right]\phi(t)\d t,
\end{align*}
and \eqref{eq:Goldstein_H} follows from \eqref{eq:Lambda_Fsharp}.

(ii) Since $\norm{f(t\,\cdot)}_{L^1(\mu_k)}=t^{-(2\gamma+d)}\norm{f}_{L^1(\mu_k)}$ by \eqref{eq:homogeneity_mu_k}, relation \eqref{eq:Fsharp_bound} gives
$$\int_{\mathbb{R}_+}\int_{\mathbb{R}^d}|f(ty)|\,|\phi(t)|\,|\mathscr{F}^{\sharp}_k(g)(y)|\d\mu_k(y)\d t\leq C^{\ast}_{\phi,1}\norm{f}_{L^1(\mu_k)}\norm{g}_{L^1(\mathbb{R}^d)}<\infty.$$
Hence, by \eqref{eq:H_phi_Adjoint_Hausdorff}, Fubini's theorem, the change of variables $y=u/t$ and relation \eqref{eq:homogeneity_mu_k}, we get
$$\int_{\mathbb{R}^d}H^{\ast}_{\phi}f(y)\,\mathscr{F}^{\sharp}_k(g)(y)\d\mu_k(y)=\int_{\mathbb{R}_+}\left[\int_{\mathbb{R}^d}f(u)\,\mathscr{F}^{\sharp}_k(g)\lrp{u/t}\d\mu_k(u)\right]\frac{\overline{\phi(t)}}{t^{2\gamma+d}}\d t,$$
and \eqref{eq:Goldstein_Hstar} follows from \eqref{eq:Lambda_Fsharp} applied at the point $1/t$. Finally, the right-hand sides of \eqref{eq:Goldstein_H} and \eqref{eq:Goldstein_Hstar} converge absolutely, since $|\Lambda_{f,g}|\leq\norm{f}_{L^1(\mu_k)}\norm{g}_{L^1(\mathbb{R}^d)}$.
\end{proof}

On $L^2$, the hypothesis $C_{\phi,2}<\infty$ suffices for both operators. This covers, for instance, the kernels of the operators $\mathcal{H}_{k,a}$ with $1-\lrp{2\gamma+d}/{2}<a\leq1$, in particular the Dunkl--Hardy operator, which are not integrable on $\mathbb{R}_+$.

\begin{theorem}\label{theo:Goldstein_Hausdorff_L2}
Let $\phi$ satisfy $C_{\phi,2}<\infty$, and let $f\in L^2(\mu_k)$ and $g\in L^2(\mu^{-1}_k)$. Then
\begin{align*}
\int_{\mathbb{R}^d}H_{\phi}f\lrp{y}\,\mathscr{F}^{\sharp}_k(g)\lrp{y}\d\mu_k\lrp{y}=\int_{\mathbb{R}^d}f\lrp{x}\,H^{\ast}_{\overline{\phi}}(\mathscr{F}^{\sharp}_k(g))\lrp{x}\d\mu_k\lrp{x},\\
\int_{\mathbb{R}^d}H^{\ast}_{\phi}f\lrp{y}\,\mathscr{F}^{\sharp}_k(g)\lrp{y}\d\mu_k\lrp{y}=\int_{\mathbb{R}^d}f\lrp{x}\,H_{\overline{\phi}}(\mathscr{F}^{\sharp}_k(g))\lrp{x}\d\mu_k\lrp{x},
\end{align*}
all the integrals being absolutely convergent.
\end{theorem}

\begin{proof}
By Lemma \ref{lem:L2_structure} (ii), $\mathscr{F}_k(H_{\phi}f)=H^{\ast}_{\overline{\phi}}\lrp{\mathscr{F}_k(f)}$, and Lemma \ref{lem:transport} (iii) with $p=2$, applied to $\overline{\phi}$, to $\mathscr{F}_k(f)$ and to $u=g$, gives the first equality, since $C^{\ast}_{\overline{\phi},2}=C_{\phi,2}$. Theorem \ref{theo:Goldstein} (ii) applied to $H_{\phi}f\in L^2(\mu_k)$ shows that the first and the third expressions are equal. For the last equality, let $v:=\mathscr{F}^{\sharp}_k(g)$, which belongs to $L^2(\mu_k)$ by Lemma \ref{lem:transport} (v). By Theorem \ref{theo:Hausdorff_adjoint_formula}, we have
$$\int_{\mathbb{R}^d}H_{\phi}f\,v\d\mu_k=\langle H_{\phi}f,\overline{v}\rangle=\langle f,H^{\ast}_{\phi}\overline{v}\rangle=\int_{\mathbb{R}^d}f\,H^{\ast}_{\overline{\phi}}v\d\mu_k,$$
since $\overline{H^{\ast}_{\phi}\overline{v}}=H^{\ast}_{\overline{\phi}}v$ by \eqref{eq:H_phi_Adjoint_Hausdorff}. The relations for $H^{\ast}_{\phi}$ are obtained in the same way from $\mathscr{F}_k(H^{\ast}_{\phi}f)=H_{\overline{\phi}}\lrp{\mathscr{F}_k(f)}$ and from $\langle H^{\ast}_{\phi}f,\overline{v}\rangle=\langle f,H_{\phi}\overline{v}\rangle$, since $\overline{H_{\phi}\overline{v}}=H_{\overline{\phi}}v$ by \eqref{eq:def_Hausdorf_Op}.

For the last assertion, we have $\mathscr{F}^{\sharp}_k=\mathscr{F}_kM^{-1}_k$ on $L^2(\mu^{-1}_k)$ by Lemma \ref{lem:transport} (v). Hence, by Lemma \ref{lem:transport} (ii) and Lemma \ref{lem:L2_structure} (ii),
$$\mathscr{F}^{\sharp}_k\mathbf{H}_{\phi}=\mathscr{F}_kH_{\phi}M^{-1}_k=H^{\ast}_{\overline{\phi}}\mathscr{F}_kM^{-1}_k=H^{\ast}_{\overline{\phi}}\mathscr{F}^{\sharp}_k,$$
and similarly $\mathscr{F}^{\sharp}_kH^{\sharp}_{\phi}=\mathscr{F}_kH^{\ast}_{\overline{\phi}}M^{-1}_k=H_{\phi}\mathscr{F}_kM^{-1}_k=H_{\phi}\mathscr{F}^{\sharp}_k$.
\end{proof}

Finally, we consider the relations of \cite[Theorems 4.1 and 5.1]{SoAm25}, which involve the Dunkl operators and the Dunkl Laplacian $\Delta_k:=\mathscr{D}^2_1+\cdots+\mathscr{D}^2_d$. By the proofs of \cite[Theorems 4.1 and 5.1]{SoAm25}, we have
\begin{equation}\label{eq:Fourier_Dunkl_op}
\begin{aligned}
\mathscr{F}_k(\mathscr{D}_ju)(x)&=ix_j\,\mathscr{F}_k(u)(x),&\qquad&u\in C^1_c(\mathbb{R}^d),\\
\mathscr{F}_k(\Delta_ku)(x)&=-|x|^2\,\mathscr{F}_k(u)(x),&&u\in C^2_c(\mathbb{R}^d).
\end{aligned}
\end{equation}
For $m\in\mathbb{Z}$, we write $t^m\phi$ for the function $t\mapsto t^m\phi(t)$.

\begin{theorem}\label{theo:Goldstein_Dunkl_op}
Let $m\in\mathbb{N}$, $j\in\{1,\ldots,d\}$, $f\in C^m_c(\mathbb{R}^d)$ and $g\in L^1(\mathbb{R}^d)$.
\begin{enumerate}[label=(\roman*)]
\item If $\int_{\mathbb{R}_+}|\phi(t)|\,(1+t^{-m})\d t<\infty$, then for every $x\in\mathbb{R}^d$,
$$x^m_j\,\mathscr{F}_k(H_{\phi}f)(x)=(-i)^m\mathscr{F}_k\lrp{H_{t^{-m}\phi}(\mathscr{D}^m_jf)}(x),$$
and
$$\int_{\mathbb{R}^d}\mathscr{F}_k(H_{\phi}f)(x)\,g(x)\,x^m_j\d x=(-i)^m\int_{\mathbb{R}^d}H_{t^{-m}\phi}(\mathscr{D}^m_jf)(y)\,\mathscr{F}^{\sharp}_k(g)(y)\d\mu_k(y).$$
\item If $\int_{\mathbb{R}_+}|\phi(t)|\,t^{-(2\gamma+d)}(1+t^m)\d t<\infty$, then for every $x\in\mathbb{R}^d$,
$$x^m_j\,\mathscr{F}_k(H^{\ast}_{\phi}f)(x)=(-i)^m\mathscr{F}_k\lrp{H^{\ast}_{t^m\phi}(\mathscr{D}^m_jf)}(x),$$
and
$$\int_{\mathbb{R}^d}\mathscr{F}_k(H^{\ast}_{\phi}f)(x)\,g(x)\,x^m_j\d x=(-i)^m\int_{\mathbb{R}^d}H^{\ast}_{t^m\phi}(\mathscr{D}^m_jf)(y)\,\mathscr{F}^{\sharp}_k(g)(y)\d\mu_k(y).$$
\item If $f\in C^{2m}_c(\mathbb{R}^d)$, then (i) and (ii) remain valid when $x^m_j$, $\mathscr{D}^m_j$, $(-i)^m$, $t^{-m}\phi$ and $t^m\phi$ are replaced by $|x|^{2m}$, $\Delta^m_k$, $(-1)^m$, $t^{-2m}\phi$ and $t^{2m}\phi$ respectively, under the hypotheses $\int_{\mathbb{R}_+}|\phi(t)|\,(1+t^{-2m})\d t<\infty$ and $\int_{\mathbb{R}_+}|\phi(t)|\,t^{-(2\gamma+d)}(1+t^{2m})\d t<\infty$ respectively.
\end{enumerate}
\end{theorem}

\begin{proof}
Let $u\in C^{\ell}_c(\mathbb{R}^d)$, $\ell\geq1$. Since $\sigma_{\alpha}y=y-\langle\alpha,y\rangle\alpha$, we have
$$\frac{u(y)-u(\sigma_{\alpha}y)}{\langle\alpha,y\rangle}=\int_0^1\big\langle\nabla u\lrp{y-s\langle\alpha,y\rangle\alpha},\alpha\big\rangle\d s,$$
and the reflections $\sigma_{\alpha}$ are orthogonal. Hence $\mathscr{D}_ju\in C^{\ell-1}_c(\mathbb{R}^d)$, its support being contained in any closed ball centered at $0$ which contains the support of $u$. By \eqref{eq:Fourier_Dunkl_op} and induction, $\mathscr{D}^m_jf$ is continuous with compact support and $x^m_j\mathscr{F}_k(f)(x)=(-i)^m\mathscr{F}_k(\mathscr{D}^m_jf)(x)$.

(i) Since $\phi$ and $t^{-m}\phi$ belong to $L^1(\mathbb{R}_+)$, Theorem \ref{theo:Fourier_Hausdorff} applied to $f$ and to $\mathscr{D}^m_jf$ gives
\begin{align*}
x^m_j\,\mathscr{F}_k(H_{\phi}f)(x)&=\int_{\mathbb{R}_+}t^{-m}(tx_j)^m\mathscr{F}_k(f)(tx)\,\phi(t)\d t=(-i)^m\int_{\mathbb{R}_+}\mathscr{F}_k(\mathscr{D}^m_jf)(tx)\,t^{-m}\phi(t)\d t\\
&=(-i)^m\mathscr{F}_k\lrp{H_{t^{-m}\phi}(\mathscr{D}^m_jf)}(x).
\end{align*}
Since $H_{t^{-m}\phi}(\mathscr{D}^m_jf)\in L^1(\mu_k)$ by Theorem \ref{theo:Hausdorff_Bdd_Lp}, the second relation follows from Theorem \ref{theo:Goldstein} (i).

(ii) By Theorem \ref{theo:Fourier_Hausdorff_adjoint}, applied to $\phi$ and to $t^m\phi$, which satisfy $C^{\ast}_{\phi,1}<\infty$ and $C^{\ast}_{t^m\phi,1}<\infty$, we get
$$x^m_j\,\mathscr{F}_k(H^{\ast}_{\phi}f)(x)=\int_{\mathbb{R}_+}t^m\lrp{\frac{x_j}{t}}^m\mathscr{F}_k(f)\lrp{x/t}\frac{\overline{\phi(t)}}{t^{2\gamma+d}}\d t=(-i)^m\mathscr{F}_k\lrp{H^{\ast}_{t^m\phi}(\mathscr{D}^m_jf)}(x),$$
and we conclude as in (i), using Remark \ref{rqe:Hausdorff_Adjoint_Bdd_Lp}.

(iii) The proof is the same, with the second relation in \eqref{eq:Fourier_Dunkl_op}, which gives $|x|^{2m}\mathscr{F}_k(f)=(-1)^m\mathscr{F}_k(\Delta^m_kf)$ for $f\in C^{2m}_c(\mathbb{R}^d)$.
\end{proof}

\begin{remark}\label{rqe:Goldstein_Dunkl_op}\rm
In general, $H_{\phi}f$ does not belong to $C^m_c(\mathbb{R}^d)$ when $f\in C^m_c(\mathbb{R}^d)$. For instance, if $f\geq0$ is continuous and not identically zero, then the function $\mathcal{H}_{k,a}f$ of Example \ref{ex:Hardy_a} does not have compact support. Therefore \cite[Theorem 4.1]{SoAm25} cannot be applied directly to $H_{\phi}f$, and the proof of Theorem \ref{theo:Goldstein_Dunkl_op} proceeds on the Fourier side. If $\phi\in L^1(\mathbb{R}_+)$ has compact support in $\mathbb{R}_+$, then $H_{\phi}$ and $H^{\ast}_{\phi}$ map $C^m_c(\mathbb{R}^d)$ into itself, and, since $\mathscr{D}_j\lrp{u(\cdot/t)}=t^{-1}(\mathscr{D}_ju)(\cdot/t)$, differentiation under the integral sign gives $\mathscr{D}^m_j(H_{\phi}f)=H_{t^{-m}\phi}(\mathscr{D}^m_jf)$ and $\mathscr{D}^m_j(H^{\ast}_{\phi}f)=H^{\ast}_{t^m\phi}(\mathscr{D}^m_jf)$. For the kernel $\phi(t)=t^{-a}\mathbb{1}_{(1,\infty)}(t)$ of Example \ref{ex:Hardy_a}, the hypotheses of Theorem \ref{theo:Goldstein_Dunkl_op} (i) are satisfied if and only if $a>1$, and those of (ii) if and only if $m<a+2\gamma+d-1$. In particular, (ii) applies to the Dunkl--Hardy operator when $m<2\gamma+d$, while (i) does not, its kernel being not integrable at infinity.
\end{remark}

\begin{example}\label{ex:Goldstein_Gauss}\rm
Let $s,t>0$ and $G_s(x):=e^{-s|x|^2}$. By \cite{Ro98} (See also \cite[Example 3.2 (i)]{SoAm25}) and \eqref{eq:inverse_L1L2}, we have $\mathscr{F}^{-1}_k\lrp{e^{-t|\cdot|^2}}=(2t)^{-(\gamma+d/2)}e^{-|\cdot|^2/4t}$, hence $\mathscr{F}_k\lrp{e^{-|\cdot|^2/4t}}=(2t)^{\gamma+d/2}e^{-t|\cdot|^2}$. Let $\phi\in L^1(\mathbb{R}_+)$ and $f:=e^{-|\cdot|^2/4t}$. By \eqref{eq:Lambda_def}, we have
$$\Lambda_{f,G_s}(\tau)=(2t)^{\gamma+d/2}\int_{\mathbb{R}^d}e^{-(s+t\tau^2)|x|^2}\d x=(2t)^{\gamma+d/2}\,\frac{\pi^{d/2}}{(s+t\tau^2)^{d/2}},\quad\tau>0,$$
and Theorem \ref{theo:Goldstein_Hausdorff_L1} (i) gives
$$\int_{\mathbb{R}^d}H_{\phi}\lrp{e^{-|\cdot|^2/4t}}(y)\,\mathscr{F}^{\sharp}_k(G_s)(y)\d\mu_k(y)=(2t)^{\gamma+d/2}\,\pi^{d/2}\int_{\mathbb{R}_+}\frac{\phi(\tau)}{(s+t\tau^2)^{d/2}}\d\tau.$$
For instance, if $d=1$ and $\phi=\mathbb{1}_{(0,1)}$, the right-hand side is equal to
$$(2t)^{\gamma+1/2}\sqrt{\frac{\pi}{t}}\;\mathrm{arsinh}\sqrt{\frac{t}{s}}.$$
\end{example}

\section{Concluding remarks}\label{sec:Conclusion}

In this section we collect some complements to the results of this paper, and we point out some related problems. As in \Cref{sec:Dunkl_Wigner,sec:Goldstein}, we write $L^p(\mu_k)$ for $L^p(\mathbb{R}^d,\mu_k)$.

Let us first return to the norms of \Cref{sec:Dunkl_Hausdorff_Op}. Relation \eqref{eq:Mellin_convolution} holds for every complex valued function $\phi$ satisfying $C_{\phi,p}<\infty$, that is, $U_pH_{\phi}U^{-1}_p$ is the convolution with $K_p$ in the variable $u$. Since $U_p$ is an isometry of $L^p(\mu_k)$ onto $L^p(S^{d-1}\times\mathbb{R},\varsigma_k\otimes\d u)$ and $\varsigma_k$ is a finite measure, Fubini's theorem and the radial functions $U^{-1}_p\lrp{\mathbb{1}_{S^{d-1}}\otimes h}$, $h\in L^p(\mathbb{R})$, show that the norm of $H_{\phi}$ on $L^p(\mu_k)$ is equal to the norm of the convolution operator $h\mapsto K_p\ast h$ on $L^p(\mathbb{R})$, and also to the norm of the restriction of $H_{\phi}$ to the radial functions. In particular, this norm depends on $k$ and $d$ only through $2\gamma+d$, and when $2\gamma+d$ is an integer $n$, it is the norm on $L^p(\mathbb{R}^n)$ of the Euclidean Hausdorff operator associated with $\phi$, that is, of $H_{\phi}$ for $k=0$ and $d=n$. For $p=1$, the norm of a convolution operator on $L^1(\mathbb{R})$ being the $L^1$ norm of its kernel, we deduce that the norm of $H_{\phi}$ on $L^1(\mu_k)$ is $C_{\phi,1}$ for every complex valued $\phi$, and in the same way the norm of $H^{\ast}_{\phi}$ is $C^{\ast}_{\phi,1}$, which completes Proposition \ref{prop:sharp_norms} and Remark \ref{rqe:Hausdorff_Adjoint_Bdd_Lp} in this case. For $1<p<\infty$, every value of the function
$$m_{\phi,p}(\xi):=\int_{\mathbb{R}_+}\phi(t)\,t^{-(2\gamma+d)(1-1/p)-i\xi}\d t=\int_{\mathbb{R}}K_p(v)\,e^{-iv\xi}\d v,\quad\xi\in\mathbb{R},$$
belongs to the spectrum of $H_{\phi}$ on $L^p(\mu_k)$ by \cite{LS-B}, hence
\begin{equation}\label{eq:conc_norm_bounds}
\sup_{\xi\in\mathbb{R}}|m_{\phi,p}(\xi)|\leq\norm{H_{\phi}}_{L^p(\mu_k)\to L^p(\mu_k)}\leq C_{\phi,p}.
\end{equation}
The right inequality is an equality when $\phi$ is nonnegative, by Proposition \ref{prop:sharp_norms}, and the left one is an equality when $p=2$, see \cite{LS-B}. For $1<p<\infty$, $p\neq2$, and a complex valued $\phi$, the norm of $H_{\phi}$ is the norm of $m_{\phi,p}$ as a Fourier multiplier of $L^p(\mathbb{R})$, and we do not know a closed formula for it.

The proof of Theorem \ref{theo:Hausdorff_Bdd_Lp} also applies to the Hardy space $H^1$ associated with the Dunkl operators, studied in \cite{An15,An19}, on which sufficient conditions for the boundedness of $H_{\phi}$ were given in \cite{DS20}. Indeed, by \cite{An19}, this space can be equipped with the norm $\norm{f}_{H^1}:=\norm{\mathcal{M}_Hf}_{L^1(\mu_k)}$, where
$$\mathcal{M}_Hf(x):=\sup\Big\{|e^{s\Delta_k}f(z)|:\ s>0,\ |x-z|^2<s\Big\}$$
is the heat maximal function. Since $\mathscr{F}_k(e^{s\Delta_k}f)=e^{-s|\cdot|^2}\mathscr{F}_k(f)$, see \cite{Ro98}, relation \eqref{eq:dilation_translation} gives $e^{s\Delta_k}(f_t)=\lrp{e^{(s/t^2)\Delta_k}f}_t$, hence $\mathcal{M}_H(f_t)=(\mathcal{M}_Hf)_t$ and $\norm{f_t}_{H^1}=\norm{f}_{H^1}$ by \eqref{eq:norm_Lp_dilatation}. Therefore $\mathcal{M}_H(H_{\phi}f)\leq H_{|\phi|}(\mathcal{M}_Hf)$, and $\norm{H_{\phi}f}_{H^1}\leq C_{\phi,1}\norm{f}_{H^1}$. In the same way, $\norm{H^{\ast}_{\phi}f}_{H^1}\leq C^{\ast}_{\phi,1}\norm{f}_{H^1}$. It would be interesting to know whether, as in Proposition \ref{prop:sharp_norms}, the constant $C_{\phi,1}$ is the norm of $H_{\phi}$ on $H^1$ when $\phi$ is nonnegative.

The conclusion of Remark \ref{rqe:rank_one} holds for every root system, as soon as $k$ is not identically zero, that is, for all nonzero $f,g\in L^2(\mu_k)$ the inequality of Proposition \ref{prop:Wigner_basic} (ii) is strict, and $\mathscr{V}_k$ satisfies no Moyal identity. Indeed, by \cite[Proposition 2.5]{Ro03} we have $\overline{E_k(-ix,y)}=E_k(ix,y)$ for $x,y\in\mathbb{R}^d$, so that the function
$$\varrho_k(x,y):=1-|E_k(-ix,y)|^2=1-E_k(-ix,y)\,E_k(ix,y)$$
is real analytic on $\mathbb{R}^d\times\mathbb{R}^d$, and nonnegative by \eqref{eq:ineq_Dunkl_kernel}. Since the zero set of a real analytic function which is not identically zero is a null set, the last paragraph of Remark \ref{rqe:rank_one} applies as soon as $\varrho_k\neq0$. By the proof of \cite[Proposition 2.4]{Ro03} and \eqref{eq:kernel_symmetry}, for $x\in\mathbb{R}^d$ we have
$$E_k(x,\cdot)=\sum_{n\geq0}E^{(n)}_k(x,\cdot),\qquad\mathscr{D}_jE^{(n)}_k(x,\cdot)=x_jE^{(n-1)}_k(x,\cdot),\quad n\geq1,\ j=1,\ldots,d,$$
where $E^{(n)}_k(x,\cdot)$ is a homogeneous polynomial of degree $n$ and $E^{(0)}_k=1$. Let $Q_k$ be the symmetric matrix defined by
$$Q_ku:=u+\sum_{\alpha\in\Re_+}k(\alpha)\langle\alpha,u\rangle\alpha,\quad u\in\mathbb{R}^d,$$
so that $\langle Q_ku,u\rangle\geq|u|^2$. As $\langle a,y\rangle-\langle a,\sigma_\alpha y\rangle=\langle\alpha,a\rangle\langle\alpha,y\rangle$, we get $\mathscr{D}_j\langle a,\cdot\rangle=(Q_ka)_j$, hence $E^{(1)}_k(x,y)=\langle Q^{-1}_kx,y\rangle$, and \cite[Theorem 2.2]{Ro03} gives $\Delta_k\langle a,\cdot\rangle^2=2\langle Q_ka,a\rangle$ for $a\in\mathbb{R}^d$. Now assume that $\varrho_k(x,\cdot)=0$ for some $x\in\mathbb{R}^d$. Since $E_k(\mp ix,y)=E_k(x,\mp iy)$ by \eqref{eq:kernel_symmetry}, the homogeneous part of degree $2$ of $\varrho_k(x,\cdot)$, namely $2E^{(2)}_k(x,\cdot)-E^{(1)}_k(x,\cdot)^2$, vanishes, and applying $\Delta_k$ to it we obtain
\begin{equation}\label{eq:conc_degree_two}
\langle Q^{-1}_kx,x\rangle=|x|^2,
\end{equation}
since $\mathscr{D}^2_jE^{(2)}_k(x,\cdot)=x_j\mathscr{D}_jE^{(1)}_k(x,\cdot)=x^2_j$ gives $\Delta_kE^{(2)}_k(x,\cdot)=|x|^2$. As the symmetric matrix $Q^{-1}_k$ satisfies $\langle Q^{-1}_ku,u\rangle\leq|u|^2$, relation \eqref{eq:conc_degree_two} implies $Q^{-1}_kx=x$, that is, $\langle\alpha,x\rangle=0$ for every $\alpha\in\Re$ with $k(\alpha)>0$. Hence $\varrho_k(x,\cdot)\neq0$ for every $x\notin H_\alpha$, where $\alpha$ is a root with $k(\alpha)>0$, and therefore $\varrho_k\neq0$.

Moreover, in the two cases of Remark \ref{rqe:rank_one}, the inequality of Proposition \ref{prop:Wigner_basic} (ii) has no converse, even up to a constant. Indeed, since $j_{\kappa}$ and $j_{\kappa}'$ tend to $0$ at infinity, we have $|E_k(-i\xi,t)|\to0$ as $|t|\to\infty$ for every $\xi$ with nonzero coordinates. By \eqref{eq:def_translation_Op}, \eqref{eq:F_k_Plancherel} and Lebesgue's dominated convergence theorem, we deduce that $\norm{\tau_tg}_{L^2(\mu_k)}\to0$ as $|t|\to\infty$ for every $g\in L^2(\mu_k)$. Since \eqref{eq:Wigner_energy} can be written as
$$\norm{\mathscr{V}_k(f,g)}^2_{L^2(\mu_k\otimes\mu_k)}=\int_{\mathbb{R}^d}|f(t)|^2\,\norm{\tau_{-t}g}^2_{L^2(\mu_k)}\d\mu_k(t),$$
the normalized indicator functions of the balls $B(t,1)$, $|t|\to\infty$, show that the map $f\mapsto\mathscr{V}_k(f,g)$ is not bounded from below on $L^2(\mu_k)$, for every window $g$. This is in contrast with the case $k=0$, where $\norm{\mathscr{V}_0(f,g)}_{L^2(\mu_0\otimes\mu_0)}=\norm{f}_{L^2(\mu_0)}\norm{g}_{L^2(\mu_0)}$ by Proposition \ref{prop:Wigner_basic}~(ii).

The results of \Cref{sec:Dunkl_Wigner,sec:Goldstein} also extend to the operators of \cite{LS-B} which average over a finite group of orthogonal maps in addition to the dilations, see Remark \ref{rqe:one_parameter}. Let $\Gamma$ be a finite group of orthogonal maps which preserve $\Re$ and $k$, for instance $\Gamma=G$, and let
$$H_{\Psi}:=\sum_{h\in\Gamma}H_{\psi_h}T_h,\qquad T_hf:=f(h^{-1}\,\cdot),$$
where $\Psi=(\psi_h)_{h\in\Gamma}$ is a family of measurable functions on $\mathbb{R}_+$. For $h\in\Gamma$, the measure $\mu_k$ is invariant under $h$, and $E_k(hx,hy)=E_k(x,y)$ for $x,y\in\mathbb{R}^d$ by \cite[Appendix A]{LS-B}, hence for $x,y\in\mathbb{C}^d$ by analytic continuation. Therefore $\mathscr{F}_k(T_hf)=T_h\mathscr{F}_k(f)$, relation \eqref{eq:def_translation_Op} gives $(\tau_xg)\circ h=\tau_{h^{-1}x}(g\circ h)$, and the changes of variables $t=hu$ in \eqref{eq:Wigner_def} and $x=hu$ in \eqref{eq:Lambda_def} give
\begin{equation}\label{eq:conc_covariance}
\mathscr{V}_k(T_hf,g)(x,y)=\mathscr{V}_k(f,T_{h^{-1}}g)(h^{-1}x,h^{-1}y),\qquad\Lambda_{T_hf,g}=\Lambda_{f,T_{h^{-1}}g}.
\end{equation}
Applying Theorems \ref{theo:Wigner_Hausdorff} and \ref{theo:Goldstein_Hausdorff_L1} to the functions $T_hf$, we deduce that, if $f,g\in L^2(\mu_k)$ and $C_{\psi_h,2}<\infty$ for every $h\in\Gamma$, then
$$\mathscr{V}_k(H_{\Psi}f,g)(x,y)=\sum_{h\in\Gamma}\int_{\mathbb{R}_+}\mathscr{V}_k\lrp{f,(T_{h^{-1}}g)(s\,\cdot)}\lrp{\frac{h^{-1}x}{s},s\,h^{-1}y}\psi_h(s)\d s,$$
and that, if $f\in L^1(\mu_k)$, $g\in L^1(\mathbb{R}^d)$ and $\psi_h\in L^1(\mathbb{R}_+)$ for every $h\in\Gamma$, then
$$\int_{\mathbb{R}^d}H_{\Psi}f(y)\,\mathscr{F}^{\sharp}_k(g)(y)\d\mu_k(y)=\sum_{h\in\Gamma}\int_{\mathbb{R}_+}\Lambda_{f,T_{h^{-1}}g}(t)\,\psi_h(t)\d t.$$
The adjoint operator of $H_{\Psi}$, which is the sum of the operators $H^{\ast}_{\psi_h}T_{h^{-1}}$, $h\in\Gamma$, is treated in the same way, with \eqref{eq:Wigner_Hstar} and \eqref{eq:Goldstein_Hstar}.

Finally, the Dunkl translations enter this paper only through \Cref{sec:Dunkl_Wigner} and Lemma \ref{lem:L2_structure}, where only their $L^2$ theory is used. Their boundedness on $L^p(\mu_k)$, $p\neq2$, is known for $G=\mathbb{Z}^d_2$ \cite{Th05} and on the radial functions \cite{Th05,Go19}, but it is an open problem in general, see \cite{Go19}. An $L^p$ version of Theorem \ref{theo:Wigner_Hausdorff} with arbitrary windows would require such bounds, while for radial windows the results of \cite{So15} already give the estimates of the last remark of \Cref{sec:Dunkl_Wigner}.

\section*{Declarations}
\noindent\textbf{Data availability} Data sharing is not applicable to this article, as no datasets were generated or analyzed during the current study.\vspace{2mm}\\
\textbf{Funding} The authors did not receive support from any organization for the submitted work.\vspace{2mm}\\
\textbf{Conflict of interest} The authors declare that they have no competing interests.\vspace{2mm}\\
\textbf{Ethical conduct} Not applicable.

\end{document}